\documentclass[11pt, a4paper]{amsart}
\usepackage[a4paper, margin=2.5cm]{geometry}
\usepackage[utf8]{inputenc}
\usepackage[T1]{fontenc}
\usepackage[english]{babel}
\usepackage{amssymb}
\usepackage{hyperref}

\numberwithin{equation}{section}
\newtheorem{theorem}{Theorem}[section]

\newtheorem{lemma}[theorem]{Lemma}
\newtheorem{corollary}[theorem]{Corollary}
\theoremstyle{definition}

\newtheorem{remark}[theorem]{Remark}
\newtheorem{example}[theorem]{Example}

\newtheorem*{balancingconj}{Balancing Conjecture}

\newcommand{\BalConj}{\hyperref[conj:bal]{Balancing Conjecture}}

\title{Balanced varieties via the Lefschetz Standard Conjecture}
\author{Luca Barbieri-Viale}
\address{Dipartimento di Matematica ``F. Enriques'', Universit\`a degli Studi di Milano\\ Via C. Saldini, 50\\ I-20133 Milano\\ Italy}
\urladdr{https://sites.unimi.it/barbieri/}
\email{luca.barbieri-viale@unimi.it}
\thanks{\emph{The author acknowledges the extremely useful assistance provided by Gemini 3 Pro and Gemini 4 Neon.}}

\begin{document}

\begin{abstract}
We show that Grothendieck's Lefschetz Standard Conjecture~$B$, the Generalized Hodge Conjecture in coniveau~$1$, and Voevodsky's Nilpotence Conjecture imply the Balancing Conjecture characterizing balanced varieties of weight $\le w$ by $H^0(X, \Omega_X^q) = 0$ for $q > w$, removing all classical Hodge Conjecture hypotheses on auxiliary products. As applications, we establish the Balancing Conjecture for all finite quotients of complex abelian threefolds (via Markman's theorem) and of stably nondegenerate abelian varieties of Albert type~I or~II, and---working on the averaging projector $p_G$---for all finite quotients of CM abelian varieties in every dimension. Finally, we prove weight-$0$ balancing for an infinite family of resolutions of anti-symplectic Borcea--Voisin Calabi--Yau threefold quotients with $b_3 > 0$.
\end{abstract}

\maketitle

\section*{Introduction}

Let $X$ be a smooth connected projective complex manifold of dimension $n \ge 1$. Following~\cite{BV96}, $X$ is \emph{balanced of weight $\le w$} ($0 \le w < n$) if there exist proper closed subschemes $Z_1, Z_2 \subsetneq X$ with $\min\{\dim Z_1, \dim Z_2\} \le w$, cycles $\Gamma_1, \Gamma_2 \in \mathrm{CH}_n(X \times X)$ supported on $Z_1 \times X$ and $X \times Z_2$ respectively, and an integer $N > 0$ such that
\[
N\Delta_X = \Gamma_1 + \Gamma_2 \quad \text{in } \mathrm{CH}_n(X \times X).
\]
As shown in~\cite[Proposition~2.4]{BV96}, being balanced of weight $\le w$ forces $H^0(X, \Omega_X^q) = 0$ for all $q > w$. The converse is the numerical criterion generalizing Bloch's conjecture~\cite[Remark~2]{BV96} and~\cite[Conjecture~1.2]{BV26}:

\phantomsection\label{conj:bal}
\begin{balancingconj}
Let $X$ be a smooth connected projective complex manifold of dimension $n$ and let $0 \le w < n$. Then
\[
X \text{ is balanced of weight } \le w \iff H^0(X, \Omega_X^q) = 0 \quad \text{for all } q > w.
\]
\end{balancingconj}

In the companion paper~\cite{BV26}, this \BalConj\ is investigated in dimension three via the fibration and pencil approach (built upon the recent Quot-scheme virtual-localization proof of Bloch's conjecture for surfaces with $p_g = 0$), settling all uniruled threefolds, all good pencils and good fibrations, and all threefolds admitting a smooth minimal model of Kodaira dimension~$0$. That approach, however, does not reach non-fibered threefolds with terminal minimal models and $b_3(X) > 0$, nor higher-dimensional varieties without good fibrations.

The purpose of the present note is to develop the complementary cohomological and quotient approaches---combining Grothendieck's Generalized Hodge Conjecture ($\mathrm{GHC}$), the Lefschetz Standard Conjecture $B$, and the Nilpotence Conjecture---first in dimension three, then in arbitrary dimension $n$, and to settle broad classes of terminal Kodaira dimension~$0$ quotients.

In Section~1, we sharpen Voisin~\cite[Theorem~3.32]{Voi14} and~\cite[Proposition~1.5]{BV26}, which assume the classical Hodge Conjecture on auxiliary products $Y \times X$ to lift the K\"unneth projectors of $\Delta_X$. Using the Grothendieck--Kleiman construction of algebraic Hodge--Riemann polarization operators from Standard Conjecture~$B$~\cite{Kle68} together with Cayley--Hamilton inversion (cf.~Vial~\cite[Theorem~1 and Proposition~2.3]{Via13b}), we eliminate these classical Hodge Conjecture hypotheses in favor of $B(X)$ and $B(\widetilde{Z}_{1,i})$ in degrees $\le i - 2$ (Lemma~\ref{lem:pol-B} and Theorem~\ref{thm:general-B}).
Moreover, $\mathrm{GHC}(X, i, 1)$ is required only for $\max\{3, w+1\} \le i \le n$, without splitting the higher niveau filtration. Specializing to dimension three (Corollary~\ref{cor:3fold-B}), the auxiliary degree is $i - 2 = 1$, where $B$ holds by the Lefschetz $(1,1)$ theorem; hence no classical Hodge Conjecture is needed for $w \le 1$, and only $B(X)$ in degrees $\le 2$ is needed for $w = 2$.

In Section~2, we apply Corollary~\ref{cor:3fold-B} to prove the \BalConj\ for every smooth projective model $X$ of a finite quotient $A/G$ of any complex abelian threefold $A$ (Theorem~\ref{thm:ab3}), combining Kimura finite-dimensionality~\cite{Kim05}, Lieberman's theorem for $B(A)$~\cite{Kle68}, Moonen--Zarhin~\cite{MZ99}, and Markman's theorem on the algebraicity of Weil classes on abelian fourfolds~\cite{Mar25}. In particular, this settles terminal $\kappa = 0$ quotients with $b_3(X) > 0$ that fall outside the fibration framework of~\cite{BV26}, such as $\mathbb{Z}/3\mathbb{Z}$-quotients of simple Weil-type abelian threefolds.

In Section~3, we extend the abelian-quotient theorem to arbitrary dimension $n \ge 2$. Passing to resolutions of $A/G$ in dimension $n \ge 4$ introduces blowup centers of dimension $\ge 2$ whose motives need not be known to be Kimura finite-dimensional; we bypass this obstruction by running the polarization and nilpotence argument directly on the Chow projector $p_G = \frac{1}{|G|} \sum_{g \in G} \Gamma_g \in \mathrm{CH}^n(A \times A)_{\mathbb{Q}}$ on $A$ itself and transferring zero-cycle support to any smooth projective model $X$ of $A/G$ (Lemma~\ref{lem:quot-transfer} and Theorem~\ref{thm:ab-master}). Combining this with Abdulali's domination theorem for CM Hodge structures~\cite{Abd05} and the recent proof of the rational Hodge Conjecture for CM abelian varieties~\cite{OAI26CM, vHS26}, we deduce the \BalConj\ in full generality for all finite quotients of complex CM abelian varieties in every dimension and every weight (Theorem~\ref{thm:CM-quot}), together with a direct counterpart for stably nondegenerate abelian varieties of Albert type~I or~II via Hazama~\cite{Haz94} (Corollary~\ref{cor:stably-nondeg}).

Finally, in Section~4, we address the sharpest $\kappa = 0$ test class highlighted in~\cite[Remark~3.6]{BV26}: resolutions $X = \widetilde{Y/\tau}$ of quotients of strict Calabi--Yau threefolds by anti-symplectic involutions with isolated fixed points ($H^{q,0}(X) = 0$ for all $q > 0$, $b_3(X) > 0$). Applying Lemma~\ref{lem:quot-transfer}(2) to Borcea--Voisin threefolds equipped with a second commuting K3 involution and a $2$-torsion elliptic translation, we prove (using only Bloch--Kas--Lieberman~\cite{BKL76}) that this infinite family is balanced of weight~$0$ (Theorem~\ref{thm:BV-quot}), and we refine the remaining $\kappa = 0$ open frontier to genuinely non-abelian, non-Borcea--Voisin anti-symplectic quotients of Picard rank~$1$ (Remark~\ref{rem:sharp-frontier}).

\medskip
\noindent\textit{Conventions.} All varieties are algebraic over $\mathbb{C}$, and $H^*(-, \mathbb{Q})$ denotes singular cohomology (with $H^{q,0}(X) = H^0(X, \Omega_X^q)$ for smooth projective $X$). For smooth projective varieties $X, X_1, X_2, X_3$ of pure dimension, we write $\delta_X : X \hookrightarrow X \times X$ for the diagonal embedding, $\Delta_X \in \mathrm{CH}_n(X \times X)$ for the diagonal cycle ($n = \dim X$), $[p] \in \mathrm{CH}_0(X)$ for the class of a closed point $p \in X$, and $[\Gamma] \in H^{2r}(X_1 \times X_2, \mathbb{Q})$ for the cohomology class of a cycle $\Gamma \in \mathrm{CH}^r(X_1 \times X_2)_{\mathbb{Q}}$. For correspondences $\Sigma \in \mathrm{CH}^b(X_1 \times X_2)_{\mathbb{Q}}$ and $\Gamma \in \mathrm{CH}^a(X_2 \times X_3)_{\mathbb{Q}}$, composition is $\Gamma \circ \Sigma := p_{13*}(p_{12}^*\Sigma \cdot p_{23}^*\Gamma) \in \mathrm{CH}^{a+b-\dim X_2}(X_1 \times X_3)_{\mathbb{Q}}$, acting covariantly on Chow groups and cohomology by $\Gamma_*(\alpha) = p_{2*}(p_1^*\alpha \cdot \Gamma)$ so that $(\Gamma \circ \Sigma)_* = \Gamma_* \circ \Sigma_*$; we write ${}^t\Gamma \in \mathrm{CH}^a(X_3 \times X_2)_{\mathbb{Q}}$ for the transpose correspondence. For a morphism $f : X_1 \to X_2$, $\Gamma_f \subset X_1 \times X_2$ denotes its graph, so that $(\Gamma_f)_* = f_*$ and $({}^t\Gamma_f)_* = f^*$. For a class $L \in \mathrm{CH}^1(X)_{\mathbb{Q}}$, we write $\Delta_{L^r} := (\delta_X)_*(L^r) \in \mathrm{CH}^{n+r}(X \times X)_{\mathbb{Q}}$ for the correspondence acting as multiplication by $L^r$.

\section{Standard Conjecture $B$, Nilpotence, and Balancing}

Recall the three classical conjectures entering our main conditional theorem for a smooth connected projective complex manifold $X$ of dimension $n$:
\begin{itemize}
    \item \emph{Generalized Hodge Conjecture $\mathrm{GHC}(X, i, 1)$~\cite{Gro69}:} The coniveau-$1$ subspace $N^1 H^i(X, \mathbb{Q}) = \sum_{f : \widetilde{Z} \to X} \mathrm{im}\bigl(f_* : H^{i-2}(\widetilde{Z}, \mathbb{Q})(-1) \to H^i(X, \mathbb{Q})\bigr)$ (over morphisms $f$ from smooth projective $(n-1)$-folds with proper image $f(\widetilde{Z}) \subsetneq X$) coincides with $F_h^1 H^i(X, \mathbb{Q})$, the largest $\mathbb{Q}$-sub-Hodge structure of $H^i(X, \mathbb{Q})$ contained in $F^1 H^i(X, \mathbb{C})$.
    \item \emph{Lefschetz Standard Conjecture $B(Y)$ in degrees $\le k$~\cite{Kle68}:} For a smooth projective variety $Y$ of pure dimension $m$ equipped with an ample class $L_Y$ and an integer $0 \le k \le m$, for every $0 \le s \le k$ there exists a cycle $\Lambda_Y^{(s)} \in \mathrm{CH}^s(Y \times Y)_{\mathbb{Q}}$ whose action on $H^{2m-s}(Y, \mathbb{Q})$ equals the inverse $(L_Y^{m-s})^{-1} : H^{2m-s}(Y, \mathbb{Q}) \xrightarrow{\sim} H^s(Y, \mathbb{Q})$ of the Hard Lefschetz isomorphism. When $Y = \bigsqcup_\alpha Y_\alpha$ is disconnected of pure dimension $m$, we require this on each connected component $Y_\alpha$. We write $B(Y)$ for $B(Y)$ in degrees $\le m$. As noted right after Lemma~\ref{lem:pol-B} (cf.~\cite[Corollary~2.10]{Kle68}), $B(Y)$ in degrees $\le k$ is independent of the choice of ample class $L_Y$.
    \item \emph{Nilpotence Conjecture~\cite{Voe95}:} Every homologically trivial correspondence in $\mathrm{CH}^n(X \times X)_{\mathbb{Q}}$ is nilpotent under composition of correspondences.
\end{itemize}

The following lemma packages the recursive construction of K\"unneth and primitive-decomposition projectors from $B$ due to Kleiman~\cite[Lemma~1.4.5, Proposition~2.3, and Lemma~2.4]{Kle68} (cf.~\cite[\S1.2]{Via13b}) in the exact degree-restricted form needed here and in Section~3.

\begin{lemma}[Algebraic polarization operators from $B$]\label{lem:pol-B}
Let $Y$ be a smooth connected projective complex manifold of dimension $m \ge 1$ with an ample divisor class $L$, and let $0 \le k \le m$. Assume that $B(Y)$ holds in degrees $\le k$ with respect to $L$. Then:
\begin{enumerate}
    \item For every $0 \le s \le k$, there exist cycles $\Pi_s(Y), \Pi_{2m-s}(Y) \in \mathrm{CH}^m(Y \times Y)_{\mathbb{Q}}$ representing the K\"unneth projectors on $H^s(Y, \mathbb{Q})$ and $H^{2m-s}(Y, \mathbb{Q})$, and a cycle $\Lambda_Y^{(s, \mathrm{pure})} \in \mathrm{CH}^s(Y \times Y)_{\mathbb{Q}}$ acting as $(L^{m-s})^{-1}$ on $H^{2m-s}(Y, \mathbb{Q})$ and as $0$ on $H^a(Y, \mathbb{Q})$ for all $a \ne 2m - s$.
    \item There exists a cycle $\widetilde{\Lambda}_Y^{(k)} \in \mathrm{CH}^k(Y \times Y)_{\mathbb{Q}}$ acting on $H^{2m-k}(Y, \mathbb{Q})$ via
    \[
    \bigl(\widetilde{\Lambda}_Y^{(k)}\bigr)_*\bigl(L^{m-k+r} a_r\bigr) = (-1)^r L^r a_r \qquad \bigl(a_r \in H^{k-2r}_{\mathrm{prim}}(Y, \mathbb{Q}), \; 0 \le r \le \lfloor k/2 \rfloor\bigr),
    \]
    and as $0$ on $H^a(Y, \mathbb{Q})$ for all $a \ne 2m - k$. Consequently, the bilinear form
    \[
    Q_Y^{(k)}(x, y) := (-1)^{\frac{k(k-1)}{2}} \int_Y \bigl(\widetilde{\Lambda}_Y^{(k)}\bigr)_*(x) \cup y
    \]
    is a polarization of the rational Hodge structure $H^{2m-k}(Y, \mathbb{Q})$.
\end{enumerate}
Moreover, $B(Y)$ in degrees $\le k$ is independent of the choice of ample class $L$; $B(Y)$ in degrees $\le 1$ holds for every $Y$; and $B(Y)$ in degrees $\le \min\{2, m\}$ holds whenever $H^{2,0}(Y) = 0$.
\end{lemma}

\begin{proof}
(1) We construct $\Pi_s(Y)$, $\Pi_{2m-s}(Y)$, and $\Lambda_Y^{(s, \mathrm{pure})}$ recursively for $s = 0, 1, \dots, k$ (cf.~\cite[Lemma~2.4]{Kle68}). For $s = 0$, take $\Lambda_Y^{(0, \mathrm{pure})} := \frac{1}{\deg(L^m)} Y \times Y \in \mathrm{CH}^0(Y \times Y)_{\mathbb{Q}}$, $\Pi_0(Y) := \Lambda_Y^{(0, \mathrm{pure})} \circ \Delta_{L^m}$, and $\Pi_{2m}(Y) := \Delta_{L^m} \circ \Lambda_Y^{(0, \mathrm{pure})}$. Suppose the cycles have been constructed for all $a < s$ ($1 \le s \le k$), and set
\[
P_s := \Delta_Y - \sum_{a=0}^{s-1}\bigl(\Pi_a(Y) + \Pi_{2m-a}(Y)\bigr) \in \mathrm{CH}^m(Y \times Y)_{\mathbb{Q}},
\]
which acts as the identity on $\bigoplus_{a=s}^{2m-s} H^a(Y, \mathbb{Q})$ and $0$ outside. If $s = m$, then $P_m = \Pi_m(Y) = \Lambda_Y^{(m, \mathrm{pure})}$ already satisfies the requirements. If $s < m$, let $\Lambda_Y^{(s)} \in \mathrm{CH}^s(Y \times Y)_{\mathbb{Q}}$ be a cycle inducing $(L^{m-s})^{-1}$ on $H^{2m-s}(Y, \mathbb{Q})$. Because $\Lambda_Y^{(s)}$ shifts cohomological degree by $-2(m - s)$, for $s \le a \le 2m - s$ we have $a - 2(m - s) \ge s$ if and only if $a = 2m - s$. Hence
\[
\Lambda_Y^{(s, \mathrm{pure})} := P_s \circ \Lambda_Y^{(s)} \circ P_s \in \mathrm{CH}^s(Y \times Y)_{\mathbb{Q}}
\]
acts as $(L^{m-s})^{-1}$ on $H^{2m-s}(Y, \mathbb{Q})$ and as $0$ on $H^a(Y, \mathbb{Q})$ for every $a \ne 2m - s$. Setting
\[
\Pi_s(Y) := \Lambda_Y^{(s, \mathrm{pure})} \circ \Delta_{L^{m-s}}, \qquad \Pi_{2m-s}(Y) := \Delta_{L^{m-s}} \circ \Lambda_Y^{(s, \mathrm{pure})}
\]
completes the induction.

(2) Define sign-adjusted projectors $\tau_s \in \mathrm{CH}^m(Y \times Y)_{\mathbb{Q}}$ for $0 \le s \le k$ recursively by $\tau_0 := \Pi_0(Y)$, $\tau_1 := \Pi_1(Y)$, and, for $2 \le s \le k$,
\[
q_s := \Delta_L \circ \Lambda_Y^{(s-2, \mathrm{pure})} \circ \Delta_{L^{m-s+1}} \circ \Pi_s(Y), \qquad \tau_s := (\Pi_s(Y) - q_s) - \Delta_L \circ \tau_{s-2} \circ \Lambda_Y^{(s-2, \mathrm{pure})} \circ \Delta_{L^{m-s+1}} \circ \Pi_s(Y).
\]
On the Lefschetz decomposition $H^s(Y, \mathbb{Q}) = H^s_{\mathrm{prim}}(Y, \mathbb{Q}) \oplus L H^{s-2}(Y, \mathbb{Q})$, we have $L^{m-s+1}(H^s_{\mathrm{prim}}(Y, \mathbb{Q})) = 0$, whereas for $x \in H^{s-2}(Y, \mathbb{Q})$, $(\Lambda_Y^{(s-2, \mathrm{pure})})_*(L^{m-s+1}(Lx)) = (\Lambda_Y^{(s-2, \mathrm{pure})})_*(L^{m-(s-2)} x) = x$. Thus $q_s$ projects $H^s(Y, \mathbb{Q})$ onto $L H^{s-2}(Y, \mathbb{Q})$ along $H^s_{\mathrm{prim}}(Y, \mathbb{Q})$, and induction on $s$ immediately shows that $\tau_s$ acts as $(-1)^r$ on $L^r H^{s-2r}_{\mathrm{prim}}(Y, \mathbb{Q})$ and $0$ outside $H^s(Y, \mathbb{Q})$. Putting
\[
\widetilde{\Lambda}_Y^{(k)} := \tau_k \circ \Lambda_Y^{(k, \mathrm{pure})} \in \mathrm{CH}^k(Y \times Y)_{\mathbb{Q}}
\]
gives the displayed action on $H^{2m-k}(Y, \mathbb{Q})$ and $0$ in all other degrees.

To check that $Q_Y^{(k)}$ polarizes $H^{2m-k}(Y, \mathbb{Q})$, note first that for $x = \sum_r L^{m-k+r} a_r$ and $y = \sum_{r'} L^{m-k+r'} b_{r'}$ with $a_r \in H^{k-2r}_{\mathrm{prim}}(Y, \mathbb{Q})$ and $b_{r'} \in H^{k-2r'}_{\mathrm{prim}}(Y, \mathbb{Q})$, the cross terms $r \ne r'$ vanish by primitivity (since $m - k + r + r' > m - (k - 2\min\{r, r'\})$). Thus
\[
Q_Y^{(k)}(x, y) = (-1)^{\frac{k(k-1)}{2}} \sum_{r=0}^{\lfloor k/2 \rfloor} (-1)^r \int_Y L^{m-k+2r} a_r \cup b_r.
\]
Using $\frac{(k-2r)(k-2r-1)}{2} \equiv \frac{k(k-1)}{2} + r \pmod{2}$, each summand carries the exact Hodge--Riemann sign $(-1)^{\frac{(k-2r)(k-2r-1)}{2}}$. If $x \in H^{p', q'}(Y) \setminus \{0\}$ ($p' + q' = 2m - k$), then each $a_r$ has pure Hodge type $(p_r, q_r) = (p' - m + k - r, q' - m + k - r)$ with $p_r - q_r = p' - q'$, so the Hodge--Riemann bilinear relations on $H^{k-2r}_{\mathrm{prim}}(Y)$ give
\[
i^{p' - q'} Q_Y^{(k)}(x, \bar{x}) = \sum_{r=0}^{\lfloor k/2 \rfloor} i^{p_r - q_r} (-1)^{\frac{(k-2r)(k-2r-1)}{2}} \int_Y L^{m-(k-2r)} a_r \cup \bar{a}_r > 0.
\]
Hodge-type orthogonality and $(-1)^{2m-k}$-symmetry are immediate, so $Q_Y^{(k)}$ polarizes $H^{2m-k}(Y, \mathbb{Q})$.

Finally, for any other ample class $L'$ on $Y$ and $0 \le s \le k$, the correspondence $\Delta_{(L')^{m-s}} \circ \Lambda_Y^{(s, \mathrm{pure})}$ acts as an automorphism on $H^{2m-s}(Y, \mathbb{Q})$ and as $0$ in all other degrees, so Cayley--Hamilton expresses $((L')^{m-s})^{-1}$ as $\Lambda_Y^{(s, \mathrm{pure})} \circ P(\Delta_{(L')^{m-s}} \circ \Lambda_Y^{(s, \mathrm{pure})}) \in \mathrm{CH}^s(Y \times Y)_{\mathbb{Q}}$; hence $B(Y)$ in degrees $\le k$ is independent of $L$. For $s = 1$, $(L^{m-1})^{-1} : H^{2m-1}(Y, \mathbb{Q}) \xrightarrow{\sim} H^1(Y, \mathbb{Q})$ corresponds by Poincar\'e duality to a $(1,1)$-Hodge class in $H^1(Y, \mathbb{Q}) \otimes H^1(Y, \mathbb{Q}) \subset H^2(Y \times Y, \mathbb{Q})$, which is algebraic by Lefschetz~$(1,1)$. If $m \ge 2$ and $H^{2,0}(Y) = 0$, then $H^2(Y, \mathbb{Q}) = \mathrm{NS}(Y)_{\mathbb{Q}}$ has a basis of divisors $D_1, \dots, D_\rho$ with nondegenerate intersection matrix $M_{ab} = \int_Y L^{m-2} D_a D_b$ (by the Hodge index theorem), and $\Lambda_Y^{(2)} := \sum_{a,b} (M^{-1})_{ab} D_a \times D_b \in \mathrm{CH}^2(Y \times Y)_{\mathbb{Q}}$ induces $(L^{m-2})^{-1} : H^{2m-2}(Y, \mathbb{Q}) \xrightarrow{\sim} H^2(Y, \mathbb{Q})$.
\end{proof}

We now give a self-contained, coniveau-$1$ version of~\cite[Proposition~2.3]{Via13b} (cf.~\cite[Theorem~3.32]{Voi14}), sharpening~\cite[Proposition~1.5]{BV26} by eliminating the classical Hodge Conjecture on auxiliary products while tracking the minimal degrees in which $B$ is used.

\begin{theorem}[From $\mathrm{GHC}$, Standard Conjecture $B$, and Nilpotence to Balancing]\label{thm:general-B}
Let $X$ be a smooth connected projective complex manifold of dimension $n \ge 2$ with $H^0(X, \Omega_X^q) = 0$ for all $q > w$ ($0 \le w < n$). Assume:
\begin{enumerate}
    \item For every integer $i$ with $\max\{3, w+1\} \le i \le n$, there exists a morphism $f_i : \widetilde{Z}_{1,i} \to X$ from a smooth projective $(n-1)$-fold (possibly disconnected) with proper image $Z_{1,i} \subsetneq X$ witnessing $\mathrm{GHC}(X, i, 1)$, so that $(f_i)_* : H^{i-2}(\widetilde{Z}_{1,i}, \mathbb{Q})(-1) \twoheadrightarrow H^i(X, \mathbb{Q})$ is surjective, and such that for $i \ge 4$ the Lefschetz Standard Conjecture $B(\widetilde{Z}_{1,i})$ holds in degrees $\le i - 2$.
    \item The Lefschetz Standard Conjecture $B(X)$ holds.
    \item The Nilpotence Conjecture holds for $X$.
\end{enumerate}
Then $X$ is balanced of weight $\le w$.
\end{theorem}

\begin{proof}
Note first that for every $i > w$, Hodge symmetry and $H^0(X, \Omega_X^i) = 0$ give $H^{i,0}(X) = H^{0,i}(X) = 0$, so $F_h^1 H^i(X, \mathbb{Q}) = H^i(X, \mathbb{Q})$ and $\mathrm{GHC}(X, i, 1)$ indeed yields a surjection onto the entire group $H^i(X, \mathbb{Q})$.

Fix a very ample divisor class $L_X$ on $X$. Let $h : Z_0 \hookrightarrow X$ be a smooth divisor in $|L_X|$ (so $h_*(1) = L_X$) and let $g : Z_2 \hookrightarrow X$ be a smooth complete intersection of $n - w$ general members of $|L_X|$ (so $\dim Z_2 = w$ and $g_*(1) = L_X^{n-w}$; when $w = 0$, $Z_2$ is a finite set of $\deg(L_X^n)$ points). Write $L_{Z_0} := h^* L_X$ and $L_{Z_2} := g^* L_X$, and write $[\Delta_X] = \sum_{j=0}^{2n} \pi_j$ for the K\"unneth decomposition in $H^{2n}(X \times X, \mathbb{Q})$. By Lemma~\ref{lem:pol-B}(1) applied to $X$, we have pure algebraic inverse Lefschetz cycles $\Lambda_X^{(s, \mathrm{pure})} \in \mathrm{CH}^s(X \times X)_{\mathbb{Q}}$ for all $0 \le s \le n - 1$.

We construct cycles $\Pi_j \in \mathrm{CH}^n(X \times X)_{\mathbb{Q}}$ with $[\Pi_j] = \pi_j$ for every $0 \le j \le 2n$ in three ranges:

\medskip
\noindent\textit{Range 1: $j \ge 2n - w$ (i.e., $s := 2n - j \le w$).}
Define
\[
\Gamma'_{2,j} := (X \times L_{Z_2}^{w-s}) \cdot (\mathrm{id}_X \times g)^*\Lambda_X^{(s, \mathrm{pure})} \in \mathrm{CH}^w(X \times Z_2)_{\mathbb{Q}}, \qquad \Pi_j := (\mathrm{id}_X \times g)_*(\Gamma'_{2,j}) \in \mathrm{CH}^n(X \times X)_{\mathbb{Q}}.
\]
For any $\alpha \in H^a(X, \mathbb{Q})$, the projection formula and flat base change along the smooth projection $p_2 : X \times X \to X$ yield
\[
(\Pi_j)_*(\alpha) = g_*\Bigl(L_{Z_2}^{w-s} \cdot g^*\bigl((\Lambda_X^{(s, \mathrm{pure})})_*(\alpha)\bigr)\Bigr) = L_X^{n-w} \cdot L_X^{w-s} \cdot (\Lambda_X^{(s, \mathrm{pure})})_*(\alpha) = L_X^{n-s}\bigl((\Lambda_X^{(s, \mathrm{pure})})_*(\alpha)\bigr),
\]
which equals $\alpha$ if $a = 2n - s = j$ and $0$ if $a \ne j$. Hence $[\Pi_j] = \pi_j$, and $\Pi_j$ is supported on $X \times Z_2$.

\medskip
\noindent\textit{Range 2: $j < n$.}
Define
\[
\Gamma'_{1,j} := (L_{Z_0}^{n-1-j} \times X) \cdot (h \times \mathrm{id}_X)^*\Lambda_X^{(j, \mathrm{pure})} \in \mathrm{CH}^{n-1}(Z_0 \times X)_{\mathbb{Q}}, \qquad \Pi_j := (h \times \mathrm{id}_X)_*(\Gamma'_{1,j}) \in \mathrm{CH}^n(X \times X)_{\mathbb{Q}}.
\]
For any $\alpha \in H^a(X, \mathbb{Q})$, we have
\[
(\Pi_j)_*(\alpha) = (\Lambda_X^{(j, \mathrm{pure})})_*\bigl(h_*(L_{Z_0}^{n-1-j} \cdot h^*\alpha)\bigr) = (\Lambda_X^{(j, \mathrm{pure})})_*\bigl(L_X^{n-j} \cdot \alpha\bigr),
\]
which equals $\alpha$ if $a = j$ and $0$ if $a \ne j$. Hence $[\Pi_j] = \pi_j$, and $\Pi_j = (h \times \mathrm{id}_X)_*(\Gamma'_{1,j})$ is supported on $Z_0 \times X$.

\medskip
\noindent\textit{Range 3: $n \le j < 2n - w$ (i.e., $w < i \le n$, where $i := 2n - j$).}
\begin{itemize}
    \item If $i = 1$, then $w = 0$ and $H^{1,0}(X) = 0$, so $H^1(X, \mathbb{Q}) = H^{2n-1}(X, \mathbb{Q}) = 0$ and we set $\Pi_{2n-1} := 0$.
    \item If $i = 2$, then $w \le 1$ and $H^{2,0}(X) = 0$, so $H^2(X, \mathbb{Q}) = \mathrm{NS}(X)_{\mathbb{Q}}$ has a basis of smooth divisors $D_1, \dots, D_\rho$ with nondegenerate intersection matrix $M_{ab} = \int_X L_X^{n-2} D_a D_b$. Putting $C_b := L_X^{n-2} \cdot D_b$, the cycle $\Pi_{2n-2} := \sum_{a,b} (M^{-1})_{ab} D_a \times C_b \in \mathrm{CH}^n(X \times X)_{\mathbb{Q}}$ satisfies $[\Pi_{2n-2}] = \pi_{2n-2}$ and pushes forward from $\bigl(\bigsqcup_a D_a\bigr) \times X$.
    \item If $i \ge 3$ and $H^i(X, \mathbb{Q}) = 0$, then $H^j(X, \mathbb{Q}) = 0$ and we set $\Pi_j := 0$. Otherwise, let $f_i : Y_i := \widetilde{Z}_{1,i} \to X$ be the morphism from~(1), where $Y_i$ has pure dimension $m := n - 1$ and $k := i - 2 \le m - 1$ (so $2m - k = 2n - i = j$). Note that $B(Y_i)$ holds in degrees $\le k$: for $i = 3$ ($k = 1$) by Lemma~\ref{lem:pol-B}, and by hypothesis~(1) for $i \ge 4$. Applying Lemma~\ref{lem:pol-B}(2) on each connected component of $Y_i$ gives a cycle $\widetilde{\Lambda}_{Y_i}^{(k)} \in \mathrm{CH}^k(Y_i \times Y_i)_{\mathbb{Q}}$ acting as $0$ outside degree $j$ and inducing a polarization $Q_{Y_i}^{(k)}$ of $H^j(Y_i, \mathbb{Q})$. Define
    \[
    A_j := (Y_i \times L_X^{n-i}) \cdot (\mathrm{id}_{Y_i} \times f_i)_*\bigl(\widetilde{\Lambda}_{Y_i}^{(k)}\bigr) \in \mathrm{CH}^{n-1}(Y_i \times X)_{\mathbb{Q}}, \qquad T_{j,\mathrm{cyc}} := (f_i \times \mathrm{id}_X)_*(A_j) \in \mathrm{CH}^n(X \times X)_{\mathbb{Q}}.
    \]
    Then $T_{j,\mathrm{cyc}}$ acts on $H^j(X, \mathbb{Q})$ as $T_j := L_X^{n-i} \circ S_j$, where $S_j := (f_i)_* \circ (\widetilde{\Lambda}_{Y_i}^{(k)})_* \circ f_i^* : H^j(X, \mathbb{Q}) \to H^i(X, \mathbb{Q})$, and acts as $0$ on $H^a(X, \mathbb{Q})$ for all $a \ne j$. Since $(f_i)_* : H^k(Y_i, \mathbb{Q}) \twoheadrightarrow H^i(X, \mathbb{Q})$ is surjective, Poincar\'e duality makes $f_i^* : H^j(X, \mathbb{Q}) \hookrightarrow H^j(Y_i, \mathbb{Q})$ injective. For $u, v \in H^j(X, \mathbb{Q})$,
    \[
    (-1)^{\frac{k(k-1)}{2}} \int_X S_j(u) \cup v = (-1)^{\frac{k(k-1)}{2}} \int_{Y_i} (\widetilde{\Lambda}_{Y_i}^{(k)})_*(f_i^* u) \cup f_i^* v = Q_{Y_i}^{(k)}(f_i^* u, f_i^* v).
    \]
    Since the restriction of a polarization to a rational sub-Hodge structure is nondegenerate, this pairing is nondegenerate on $H^j(X, \mathbb{Q})$, so $S_j : H^j(X, \mathbb{Q}) \xrightarrow{\sim} H^i(X, \mathbb{Q})$ is an isomorphism. Composing with the Hard Lefschetz isomorphism $L_X^{n-i} : H^i(X, \mathbb{Q}) \xrightarrow{\sim} H^j(X, \mathbb{Q})$ shows that $T_j$ is an automorphism of $H^j(X, \mathbb{Q})$. By Cayley--Hamilton, $T_j^{-1} = P_j(T_j)$ for some polynomial $P_j(t) \in \mathbb{Q}[t]$. Setting
    \[
    \Pi_j := P_j(T_{j,\mathrm{cyc}}) \circ T_{j,\mathrm{cyc}} = (f_i \times \mathrm{id}_X)_*\bigl(P_j(T_{j,\mathrm{cyc}}) \circ A_j\bigr) \in \mathrm{CH}^n(X \times X)_{\mathbb{Q}},
    \]
    we obtain $[\Pi_j] = \pi_j$, and $\Pi_j$ pushes forward from $Y_i \times X$.
\end{itemize}

\medskip
\noindent\textit{Conclusion via Nilpotence.}
Set $\Gamma'_2 := \sum_{j \ge 2n-w} \Gamma'_{2,j}$, $\Gamma_2 := \sum_{j \ge 2n-w} \Pi_j = (\mathrm{id}_X \times g)_*(\Gamma'_2)$ (supported on $X \times Z_2$), and $\Gamma_1 := \sum_{j < 2n-w} \Pi_j$, so that $\Gamma_1 = \sum_\alpha (f_\alpha \times \mathrm{id}_X)_*(\Gamma'_{1,\alpha})$ for a finite list of morphisms $f_\alpha : Y_\alpha \to X$ from smooth projective $(n-1)$-folds. Then $E := \Delta_X - (\Gamma_1 + \Gamma_2) \in \mathrm{CH}^n(X \times X)_{\mathbb{Q}}$ is homologically trivial. By~(3), $E^{\circ N_0} = 0$ for some $N_0 \ge 1$, whence $\Delta_X = (\Gamma_1 + \Gamma_2) \circ R(\Gamma_1 + \Gamma_2)$ for $R(t) := \sum_{r=1}^{N_0} \binom{N_0}{r} (-1)^{r-1} t^{r-1}$. Acting on the generic point $[\eta_X] \in \mathrm{CH}_0(X_{\mathbb{C}(X)})_{\mathbb{Q}} = \mathrm{CH}^n(X_{\mathbb{C}(X)})_{\mathbb{Q}}$ and setting $z' := R(\Gamma_1 + \Gamma_2)_*([\eta_X])$, every term of $(\Gamma_1)_*(z')$ factors through $f_\alpha^*(z') \in \mathrm{CH}^n((Y_\alpha)_{\mathbb{C}(X)})_{\mathbb{Q}} = 0$ (since $\dim Y_\alpha = n - 1$). Thus $[\eta_X] = g_*((\Gamma'_2)_*(z')) \in g_*\bigl(\mathrm{CH}_0((Z_2)_{\mathbb{C}(X)})_{\mathbb{Q}}\bigr)$. Spreading out from $\mathbb{C}(X)$ via the localization sequence (as in~\cite[Proposition~1]{BS83} and~\cite[Proposition~1.5]{BV26}) yields a balancing of $X$ of weight $\le w$.
\end{proof}

Specializing Theorem~\ref{thm:general-B} to dimension three recovers the threefold case of~\cite[Proposition~2.3]{Via13b}, where the classical Hodge Conjecture disappears:

\begin{corollary}[Threefold sharpening]\label{cor:3fold-B}
Let $X$ be a smooth connected projective complex threefold with $H^0(X, \Omega_X^q) = 0$ for all $q > w$ ($w \in \{0, 1, 2\}$). Assume:
\begin{enumerate}
    \item $\mathrm{GHC}(X, 3, 1)$ holds (vacuous if $b_3(X) = 0$);
    \item the Nilpotence Conjecture holds for $X$;
    \item if $w = 2$, the Lefschetz Standard Conjecture $B(X)$ holds in degrees $\le 2$.
\end{enumerate}
Then $X$ is balanced of weight $\le w$.
\end{corollary}

\begin{proof}
For $n = 3$, the range $\max\{4, w+1\} \le i \le 3$ is empty, so no $B(\widetilde{Z}_{1,i})$ hypothesis is required. Moreover, $B(X)$ requires only degrees $s \le 2$; degrees $0$ and $1$ hold automatically by Lemma~\ref{lem:pol-B}, and degree~$2$ holds when $w \le 1$ (since $H^{2,0}(X) = 0$) and by~(3) when $w = 2$. Thus Theorem~\ref{thm:general-B} applies directly.
\end{proof}

\begin{remark}[Correspondence-witness variant]\label{rem:corr-witness}
In Range~3 of Theorem~\ref{thm:general-B}, one does not need $\mathrm{GHC}(X, i, 1)$ to be witnessed by a morphism from an $(n-1)$-fold satisfying $B$. If instead there exists a smooth projective variety $B_i$ of pure dimension $g_i \ge i - 2$ satisfying $B(B_i)$ in degrees $\le i - 2$ and an algebraic correspondence $\Gamma_i \in \mathrm{CH}^{g_i+1}(B_i \times X)_{\mathbb{Q}}$ such that $(\Gamma_i)_* : H^{i-2}(B_i, \mathbb{Q})(-1) \twoheadrightarrow H^i(X, \mathbb{Q})$ is surjective, then replacing $(f_i \times f_i)_*(\widetilde{\Lambda}_{Y_i}^{(k)})$ by $\Gamma_i \circ \widetilde{\Lambda}_{B_i}^{(k)} \circ {}^t\Gamma_i \in \mathrm{CH}^i(X \times X)_{\mathbb{Q}}$ yields the identical polarization and Cayley--Hamilton conclusion: since $\dim \Gamma_i = (g_i + n) - (g_i + 1) = n - 1$, choosing a cycle representative of $\Gamma_i$ and resolving each irreducible component $W_\alpha \subset B_i \times X$ of its support to a smooth projective $(n-1)$-fold $\widetilde{W}_\alpha$ expresses ${}^t\Gamma_i$ as a sum of pushforwards along $(a_\alpha \times \mathrm{id}_{B_i})_*$ with $a_\alpha : \widetilde{W}_\alpha \to X$, so every term still annihilates $\mathrm{CH}_0(X_{\mathbb{C}(X)})_{\mathbb{Q}}$. This is the exact mechanism we exploit in Section~3.
\end{remark}

\section{Finite Quotients of Abelian Threefolds}

As a first application of Corollary~\ref{cor:3fold-B}, we prove the \BalConj\ for every smooth projective model of a finite quotient of a complex abelian threefold. Unlike the higher-dimensional CM theorem of Section~3, this result does not depend on~\cite{OAI26CM, vHS26}: it relies solely on Markman's theorem on Weil classes~\cite{Mar25} and Moonen--Zarhin~\cite{MZ99}.

\begin{theorem}[Abelian-threefold quotients]\label{thm:ab3}
Let $A$ be a complex abelian threefold, let $G \subset \mathrm{Aut}(A)$ be a finite group of automorphisms (as a variety), and let $X$ be any smooth projective birational model of the quotient $A/G$. Then the \BalConj\ holds for $X$ and for every $w \in \{0, 1, 2\}$.
\end{theorem}

\begin{proof}
If $H^0(X, \Omega_X^q) \ne 0$ for some $q > w$, then~\cite[Proposition~2.4]{BV96} rules out weight $\le w$ and the \BalConj\ holds. Assume therefore that $H^0(X, \Omega_X^q) = 0$ for all $q > w$ ($w \in \{0, 1, 2\}$).
Resolving the indeterminacy of $A \dashrightarrow X$ yields a sequence of blowups $\pi : \widetilde{A} \to A$ along smooth connected centers (points and smooth connected curves $C_k$) together with a proper surjective generically finite morphism $\tilde{q} : \widetilde{A} \to X$ of degree $d = |G|$. We verify the three hypotheses of Corollary~\ref{cor:3fold-B} for $X$:

\medskip
\noindent\textit{1. Nilpotence.}
The rational Chow motive $h(A)_{\mathbb{Q}}$ is Kimura finite-dimensional~\cite[Example~9.1]{Kim05}. Since motives of points and smooth curves are finite-dimensional, the blowup formula implies that $h(\widetilde{A})_{\mathbb{Q}}$ is Kimura finite-dimensional. Because $\frac{1}{d}\Gamma_{\tilde{q}} \circ {}^t\Gamma_{\tilde{q}} = \mathrm{id}_{h(X)_{\mathbb{Q}}}$, $h(X)_{\mathbb{Q}}$ is a direct summand of $h(\widetilde{A})_{\mathbb{Q}}$ and is therefore Kimura finite-dimensional. By~\cite[Proposition~7.5]{Kim05}, every homologically trivial correspondence in $\mathrm{CH}^3(X \times X)_{\mathbb{Q}}$ is nilpotent.

\medskip
\noindent\textit{2. Lefschetz Standard Conjecture $B(X)$ in degrees $\le 2$.}
By Lieberman's theorem~\cite[Theorem~2A11]{Kle68}, $B(A)$ holds, so Lemma~\ref{lem:pol-B}(2) provides a cycle $\widetilde{\Lambda}_A^{(2)} \in \mathrm{CH}^2(A \times A)_{\mathbb{Q}}$ polarizing $H^4(A, \mathbb{Q})$. For any single blowup $\pi_0 : \widetilde{Y} \to Y$ of a smooth projective threefold along a point or smooth connected curve with exceptional divisor $E$ and line/fiber class $f$ ($E \cdot f = -1$, $\pi_{0*}(E) = 0$, $\pi_{0*}(f) = 0$), we have a direct-sum decomposition $H^4(\widetilde{Y}, \mathbb{Q}) = \pi_0^* H^4(Y, \mathbb{Q}) \oplus \mathbb{Q}[f]$. If $\widetilde{\Lambda}_Y^{(2)} \in \mathrm{CH}^2(Y \times Y)_{\mathbb{Q}}$ polarizes $H^4(Y, \mathbb{Q})$, then
\[
\widetilde{\Lambda}_{\widetilde{Y}}^{(2)} := (\pi_0 \times \pi_0)^*\widetilde{\Lambda}_Y^{(2)} - E \times E \in \mathrm{CH}^2(\widetilde{Y} \times \widetilde{Y})_{\mathbb{Q}}
\]
preserves the decomposition, restricts to $\widetilde{\Lambda}_Y^{(2)}$ on $\pi_0^* H^4(Y, \mathbb{Q})$, and sends $[f]$ to $+[E]$ (giving $-\int_{\widetilde{Y}} (\widetilde{\Lambda}_{\widetilde{Y}}^{(2)})_*([f]) \cup [f] = -\int_{\widetilde{Y}} [E] \cup [f] = +1 > 0$), so the two summands are orthogonal for $Q_{\widetilde{Y}}^{(2)}$ and $\widetilde{\Lambda}_{\widetilde{Y}}^{(2)}$ polarizes $H^4(\widetilde{Y}, \mathbb{Q})$. Inducting along the blowup sequence $\pi : \widetilde{A} \to A$ yields a cycle $\widetilde{\Lambda}_{\widetilde{A}}^{(2)} \in \mathrm{CH}^2(\widetilde{A} \times \widetilde{A})_{\mathbb{Q}}$ inducing a polarization $Q_{\widetilde{A}}^{(2)}$ on $H^4(\widetilde{A}, \mathbb{Q})$. Its restriction to the rational sub-Hodge structure $\tilde{q}^* H^4(X, \mathbb{Q})$ is nondegenerate, so $S := (\tilde{q} \times \tilde{q})_*(\widetilde{\Lambda}_{\widetilde{A}}^{(2)}) \in \mathrm{CH}^2(X \times X)_{\mathbb{Q}}$ induces an isomorphism $S_* : H^4(X, \mathbb{Q}) \xrightarrow{\sim} H^2(X, \mathbb{Q})$. Fixing an ample class $L_X$ on $X$, the composite $L_X \circ S_*$ is an automorphism of $H^4(X, \mathbb{Q})$, so by Cayley--Hamilton there is a polynomial $P(t) \in \mathbb{Q}[t]$ such that the algebraic cycle $S \circ P(\Delta_{L_X} \circ S) \in \mathrm{CH}^2(X \times X)_{\mathbb{Q}}$ induces $L_X^{-1} : H^4(X, \mathbb{Q}) \xrightarrow{\sim} H^2(X, \mathbb{Q})$.

\medskip
\noindent\textit{3. Generalized Hodge Conjecture $\mathrm{GHC}(X, 3, 1)$.}
We first establish $\mathrm{GHC}(A, 3, 1)$ for every complex abelian threefold $A$ (using the low-dimensional Hodge group classifications summarized in~\cite[\S2]{MZ99}). Write $H^3(A, \mathbb{Q}) = (\mathrm{NS}(A)_{\mathbb{Q}} \cdot H^1(A, \mathbb{Q})) \oplus W$; the first summand already lies in $N^1 H^3(A, \mathbb{Q})$ since $\mathrm{NS}(A)_{\mathbb{Q}}$ is spanned by smooth ample divisors. We claim that every nonzero irreducible rational level-$1$ sub-Hodge structure $V \subset W$ satisfies $\dim_{\mathbb{Q}} V \le 4$:
\begin{enumerate}
    \item[(a)] \emph{$A \sim E_1 \times E_2 \times E_3$:} If $E_1, E_2, E_3$ are pairwise non-isogenous, then $\mathrm{Hg}(A) = \mathrm{Hg}(E_1) \times \mathrm{Hg}(E_2) \times \mathrm{Hg}(E_3)$ (by Goursat's lemma on $\mathrm{SL}_2$-factors and linear disjointness of any three distinct imaginary quadratic fields $K_1, K_2, K_3$, since the third quadratic subfield of $K_1 K_2$ is real). Because the tensor product of the endomorphism fields $\mathrm{End}_{\mathrm{Hg}(E_r)}(H^1(E_r, \mathbb{Q}))$ is a field, $W = H^1(E_1, \mathbb{Q}) \otimes H^1(E_2, \mathbb{Q}) \otimes H^1(E_3, \mathbb{Q})$ is $\mathbb{Q}$-irreducible, giving $V = 0$. If $E_1 \sim E_2$, then $\rho(E_1 \times E_2) \ge 3$, so $W \subset T(E_1 \times E_2) \otimes H^1(E_3, \mathbb{Q})$ has $\dim_{\mathbb{Q}} W \le 6$; its irreducible $(3,0)$-summand has dimension $\ge 2$, leaving $\dim_{\mathbb{Q}} V \le 4$.
    \item[(b)] \emph{$A \sim S \times E$ with $S$ a simple abelian surface:} By Albert's classification (and Shimura's exclusion of imaginary quadratic $\mathrm{End}^0(S)$ for simple surfaces), $\mathrm{End}^0(S)$ is either $\mathbb{Q}$, a real quadratic field $F$, an indefinite quaternion algebra over $\mathbb{Q}$, or a primitive quartic CM field $L$. For $\mathbb{Q}$ or $F$, $\mathrm{Hg}(S)$ is $\mathrm{Sp}_4$ or $\mathrm{Res}_{F/\mathbb{Q}}\mathrm{SL}_2$ (which is $\mathbb{Q}$-simple with $T(S)$ absolutely irreducible), so $\mathrm{Hg}(S \times E) = \mathrm{Hg}(S) \times \mathrm{Hg}(E)$ and $W = T(S) \otimes H^1(E, \mathbb{Q})$ is $\mathbb{Q}$-irreducible ($V = 0$). For an indefinite quaternion algebra, $\rho(S) \ge 3$ gives $\dim_{\mathbb{Q}} T(S) \le 3$ and $\dim_{\mathbb{Q}} W \le 6$, leaving $\dim_{\mathbb{Q}} V \le 4$. For a primitive quartic CM type $(L, \Phi_S)$ with reflex field $L^*$ ($[L^* : \mathbb{Q}] = 4$), we have $\dim_{\mathbb{Q}} T(S) = 4$ and $\dim_{\mathbb{Q}} W = 8$. If $E$ is non-CM, then $\mathrm{Hg}(S \times E) = \mathrm{Hg}(S) \times \mathrm{SL}_2$ and $W = T(S) \otimes H^1(E, \mathbb{Q})$ is $\mathbb{Q}$-irreducible (since $\mathrm{End}_{\mathrm{Hg}(S)}(T(S)) = L^*$ is a field), giving $V = 0$. If $E$ is of CM type $(K_E, \Phi_E)$, pairing the $(3,0)$-weight $\chi_{\Phi_S} + \chi_{\Phi_E}$ with the Hodge cocharacter shows that any $g \in \mathrm{Gal}(\overline{\mathbb{Q}}/\mathbb{Q})$ fixing it on the Mumford--Tate torus satisfies $|g(\Phi_S) \cap \Phi_S| + |g(\Phi_E) \cap \Phi_E| = 3$, hence $g(\Phi_S) = \Phi_S$; thus the $(3,0)$-summand has dimension $\ge [L^* : \mathbb{Q}] = 4$, leaving $\dim_{\mathbb{Q}} V \le 4$.
    \item[(c)] \emph{$A$ simple:} By Albert's classification, either $\mathrm{End}^0(A)$ is totally real of degree $1$ or $3$ (so $\mathrm{Hg}(A)$ is $\mathrm{Sp}_6$ or $\mathrm{Res}_{F/\mathbb{Q}}\mathrm{SL}_2$, and $W$ is irreducible of dimension $14$ or $8$, giving $V = 0$), or $\mathrm{End}^0(A) = K$ is imaginary quadratic acting with signature $(2,1)$ (where $\mathrm{Hg}(A)_{\mathbb{R}} \cong \mathrm{U}(2,1)$ and the unique level-$1$ summand in $H^3_{\mathrm{prim}}(A, \mathbb{Q})$ is the $2$-dimensional Weil subspace $V_{\mathrm{Weil}}$), or $A$ has a primitive sextic CM type $(K, \Phi)$.
In the CM case, the totally real cubic subfield $K_0 \subset K$ supplies three independent classes in $\mathrm{NS}(A)_{\mathbb{Q}}$ whose cup-product with $H^1(A, \mathbb{Q})$ has dimension $12$, so $\dim_{\mathbb{Q}} W \le 8$.
Let $L/\mathbb{Q}$ be the Galois closure of $K$ with $G_L = \mathrm{Gal}(L/\mathbb{Q})$, $H_K = \mathrm{Gal}(L/K)$, and lift $\Phi$ to $\widetilde{\Phi} \subset G_L$ (right-invariant under $H_K$ with $|\widetilde{\Phi}| = \frac{1}{2}|G_L|$), so that $H_{K^*} := \mathrm{Gal}(L/K^*) = \{g \in G_L : g\widetilde{\Phi} = \widetilde{\Phi}\}$. Pairing $g(\chi_\Phi)$ with the Hodge cocharacter equals $|g(\Phi) \cap \Phi|$, which is $3$ if and only if $g \in H_{K^*}$; hence the irreducible $(3,0)$-summand of $W$ has dimension $[K^* : \mathbb{Q}]$. Since complex conjugation $c$ satisfies $c\widetilde{\Phi} \cap \widetilde{\Phi} = \emptyset$, we have $c \notin H_{K^*}$, so $K^*$ is a CM field of even degree $[K^* : \mathbb{Q}] \ge 2$. If $[K^* : \mathbb{Q}] = 2$, then $|H_{K^*}| = \frac{1}{2}|G_L| = |\widetilde{\Phi}|$, so $\widetilde{\Phi}$ is a single right coset of the normal subgroup $H_{K^*}$; right $H_K$-invariance of $\widetilde{\Phi}$ then forces $H_K \subset H_{K^*}$, whence $K^* \subset K$ and $\Phi$ is lifted from $K^*$, contradicting primitivity. Thus $[K^* : \mathbb{Q}] \ge 4$, leaving $\dim_{\mathbb{Q}} V \le 8 - 4 = 4$.
\end{enumerate}

For every nonzero irreducible level-$1$ summand $V \subset W$, let $B$ be a complex abelian variety of dimension $g = \frac{1}{2}\dim_{\mathbb{Q}} V \in \{1, 2\}$ with $H^1(B, \mathbb{Q}) \cong V(1)$. The inclusion $H^1(B, \mathbb{Q})(-1) \hookrightarrow H^3(A, \mathbb{Q})$ corresponds by Poincar\'e duality to a Hodge class in $H^{2g-1}(B, \mathbb{Q}) \otimes H^3(A, \mathbb{Q}) \subset H^{2g+2}(B \times A, \mathbb{Q})$. Since $\dim(B \times A) = g + 3 \le 5$, combining Moonen--Zarhin~\cite[Theorems~0.1 and~0.2]{MZ99} with Markman's theorem on Weil classes~\cite{Mar25} (see also~\cite[Corollary~1.6.1]{Mar25}, \cite[Corollary~1.3]{Mar26}, and~\cite[Th\'eor\`eme~1.3]{Voi26}) represents this Hodge class by a $2$-cycle $\Gamma$ on $B \times A$ with $\mathbb{Q}$-coefficients. Since every component of $\Gamma$ projects to a subvariety of $A$ of dimension $\le 2 < 3$, we have $V = \Gamma_*(H^1(B, \mathbb{Q})(-1)) \subset N^1 H^3(A, \mathbb{Q})$. This proves $\mathrm{GHC}(A, 3, 1)$.

By the blowup formula applied inductively along $\pi : \widetilde{A} \to A$, $H^3(\widetilde{A}, \mathbb{Q}) = \pi^* H^3(A, \mathbb{Q}) \oplus H^3_{\mathrm{exc}}$, where every class in $H^3_{\mathrm{exc}}$ is pulled back from the Gysin image of a smooth exceptional divisor and therefore lies in $N^1 H^3(\widetilde{A}, \mathbb{Q})$. Since $H^{3,0}(X) = 0$ and birational pullback preserves geometric coniveau~$1$, the $\pi^* H^3(A, \mathbb{Q})$-component of $\tilde{q}^* H^3(X, \mathbb{Q})$ lies in $\pi^* F_h^1 H^3(A, \mathbb{Q}) = \pi^* N^1 H^3(A, \mathbb{Q}) \subset N^1 H^3(\widetilde{A}, \mathbb{Q})$. Pushing forward along $\tilde{q}_*$ preserves geometric coniveau~$1$, so $\tilde{q}_*\tilde{q}^* = d\cdot\mathrm{id}$ yields $H^3(X, \mathbb{Q}) = N^1 H^3(X, \mathbb{Q})$.

All three hypotheses of Corollary~\ref{cor:3fold-B} are therefore satisfied, proving the \BalConj\ for $X$.
\end{proof}

\begin{example}[A non-Kummer terminal $\kappa = 0$ threefold with $b_3 > 0$]
Let $A$ be a general simple Weil-type abelian threefold with $\mathbb{Z}[\zeta_3] \subset \mathrm{End}(A)$ acting on $T_0 A$ with eigenvalues $(\zeta_3, \zeta_3, \zeta_3^2)$, and let $G = \langle \zeta_3 \rangle \cong \mathbb{Z}/3\mathbb{Z}$. The quotient $A/G$ has $27$ isolated fixed points of type $\frac{1}{3}(1, 1, 2)$, which are terminal (Reid--Tai ages $4/3 > 1$ and $5/3 > 1$). A toric resolution $X = \widetilde{A/G}$ has $\kappa(X) = 0$ with a non-smooth terminal minimal model, $H^{1,0}(X) = H^{3,0}(X) = 0$, $H^{2,0}(X) \cong \mathbb{C}^2$ ($w = 2$, by Lemma~\ref{lem:quot-transfer}(1)), and $b_3(X) = 2$ (coming from the Weil subspace $V_{\mathrm{Weil}} \subset H^3_{\mathrm{prim}}(A, \mathbb{Q})$, as the toric exceptional divisors are smooth rational surfaces with acyclic dual complex). Because $A$ is simple and $\dim H^{2,0}(X) = 2$, $X$ lies outside the good-fibration and smooth-minimal-model results of~\cite{BV26}, yet Theorem~\ref{thm:ab3} shows that $X$ is balanced of exact minimal weight~$2$.
\end{example}

\section{Finite Quotients of Abelian Varieties in Arbitrary Dimension}

In dimension $n \ge 4$, resolving $A/G$ introduces blowup centers of dimension up to $n - 2$, so passing to $h(X)_{\mathbb{Q}}$ via $\widetilde{A} \to X$ would require Kimura finite-dimensionality and $B$ on those centers. We avoid this completely by working on the Chow projector $p_G$ on $A$ itself and transferring zero-cycle support to $X$.

\begin{lemma}[Holomorphic forms and zero-cycle transfer for finite quotients]\label{lem:quot-transfer}
Let $A$ be a smooth connected projective complex manifold of dimension $n \ge 1$, let $G \subset \mathrm{Aut}(A)$ be a finite group of automorphisms, and let $X$ be any smooth projective birational model of $A/G$.
\begin{enumerate}
    \item For every integer $q \ge 0$, there is a canonical isomorphism $H^0(X, \Omega_X^q) \cong H^0(A, \Omega_A^q)^G$.
    \item Let $\Omega \supset \mathbb{C}$ be a universal domain containing $\mathbb{C}(X)$. If there exists a closed $\mathbb{C}$-subscheme $Z \subset A$ of dimension $\le w$ ($0 \le w < n$) such that
    \[
    \mathrm{CH}_0(A_\Omega)_{\mathbb{Q}}^G \subset \mathrm{im}\bigl(\mathrm{CH}_0(Z_\Omega)_{\mathbb{Q}} \to \mathrm{CH}_0(A_\Omega)_{\mathbb{Q}}\bigr),
    \]
    then $X$ is balanced over $\mathbb{C}$ of weight $\le w$.
\end{enumerate}
\end{lemma}

\begin{proof}
(1) Since $H^0(-, \Omega^q)$ is a birational invariant of smooth projective varieties, we may replace $X$ by a resolution of singularities $\rho : X \to A/G$. Resolve $A \dashrightarrow X$ to obtain a smooth projective $n$-fold $\widetilde{A}$ with a proper birational morphism $\pi : \widetilde{A} \to A$ and a proper surjective generically finite morphism $\tilde{q} : \widetilde{A} \to X$ of degree $d = |G|$ satisfying $\rho \circ \tilde{q} = q_0 \circ \pi$, where $q_0 : A \to A/G$ is the quotient map. By Deligne's mixed Hodge theory~\cite[\S8.2]{Del74} and finite-group transfer, $q_0^* : H^q(A/G, \mathbb{Q}) \xrightarrow{\sim} H^q(A, \mathbb{Q})^G$ is an isomorphism of pure Hodge structures of weight $q$, giving $H^{q,0}(A/G) \cong H^{q,0}(A)^G$ (where $H^{q,0}(A/G) := \mathrm{Gr}_F^q H^q(A/G, \mathbb{C})$). Taking $(q,0)$-parts in $\tilde{q}^* \circ \rho^* = \pi^* \circ q_0^*$, the map $\pi^* : H^{q,0}(A) \xrightarrow{\sim} H^{q,0}(\widetilde{A})$ is an isomorphism (by birational invariance of holomorphic forms), and $\tilde{q}^* : H^{q,0}(X) \hookrightarrow H^{q,0}(\widetilde{A})$ is injective (since $\tilde{q}$ is dominant). Over a dense $G$-invariant Zariski open $V \subset A$ on which $G$ acts freely and such that $\pi$ is an isomorphism over $V$ and $\rho$ is an isomorphism over $U := V/G$, the map $\tilde{q}|_{\pi^{-1}(V)} = \rho^{-1} \circ q_0|_V$ is $G$-invariant, so for every $\omega \in H^{q,0}(X)$ the form $(\pi^*)^{-1}(\tilde{q}^*\omega) \in H^{q,0}(A)$ is $G$-invariant on $V$ and hence on $A$; thus $\tilde{q}^*(H^{q,0}(X)) \subset \pi^*(H^{q,0}(A)^G)$. Consequently $\rho^* : H^{q,0}(A/G) \to H^{q,0}(X)$ is both injective and surjective, yielding $H^0(X, \Omega_X^q) \cong H^0(A, \Omega_A^q)^G$.

(2) Resolving the indeterminacy of $A \dashrightarrow X$ yields a proper birational morphism $\pi : \widetilde{A} \to A$, a proper surjective generically finite morphism $\tilde{q} : \widetilde{A} \to X$ of degree $d = |G|$, and a dense $G$-invariant Zariski open $V \subset A$ on which $G$ acts freely such that $\pi$ is an isomorphism over $V$ and the birational map $A/G \dashrightarrow X$ is an isomorphism over $U := V/G \hookrightarrow X$. For each irreducible component $W_r$ of $Z$ with generic point $\xi_r$, choose a closed point $y_r \in \pi^{-1}(\xi_r)$ and set $\widetilde{Z} := \bigcup_r \overline{\{y_r\}} \subset \pi^{-1}(Z)$ (with reduced structure). Then $\widetilde{Z}$ is defined over $\mathbb{C}$, $\dim \widetilde{Z} \le \dim Z \le w$, and $\pi|_{\widetilde{Z}} : \widetilde{Z} \to Z$ is proper and surjective.

Let $z \in \mathrm{CH}_0(X_\Omega)_{\mathbb{Q}}$. Moving $z$ into $U(\Omega)$ via Chow's moving lemma on the smooth projective variety $X_\Omega$, for every $\bar{p} \in U(\Omega)$ with $q_0^{-1}(\bar{p}) = \{g(p) : g \in G\} \subset V(\Omega)$ we have $\pi_*(\tilde{q}^*[\bar{p}]) = \sum_{g \in G} [g(p)] \in \mathrm{CH}_0(A_\Omega)_{\mathbb{Q}}^G$; hence $\pi_*(\tilde{q}^*(z)) \in \mathrm{CH}_0(A_\Omega)_{\mathbb{Q}}^G$. By hypothesis, $\pi_*(\tilde{q}^*(z))$ is represented by a $0$-cycle $\gamma$ supported on $Z_\Omega$. Because $\Omega$ is algebraically closed and $\widetilde{Z}(\Omega) \to Z(\Omega)$ is surjective, $\gamma$ lifts to a $0$-cycle $\tilde{\gamma}$ supported on $\widetilde{Z}_\Omega$ with $\pi_*(\tilde{\gamma}) = \pi_*(\tilde{q}^*(z))$ in $\mathrm{CH}_0(A_\Omega)_{\mathbb{Q}}$. Since $\pi : \widetilde{A} \to A$ is a proper birational morphism of smooth projective varieties, $\pi_* : \mathrm{CH}_0(\widetilde{A}_\Omega)_{\mathbb{Q}} \xrightarrow{\sim} \mathrm{CH}_0(A_\Omega)_{\mathbb{Q}}$ is an isomorphism~\cite[Example~16.1.11]{Ful98}, forcing $\tilde{q}^*(z) = \tilde{\gamma}$ in $\mathrm{CH}_0(\widetilde{A}_\Omega)_{\mathbb{Q}}$. Pushing forward along $\tilde{q}$ yields
\[
d \cdot z = \tilde{q}_*(\tilde{\gamma}) \in \mathrm{im}\bigl(\mathrm{CH}_0((Z')_\Omega)_{\mathbb{Q}} \to \mathrm{CH}_0(X_\Omega)_{\mathbb{Q}}\bigr),
\]
where $Z' := \tilde{q}(\widetilde{Z}) \subset X$ is a closed $\mathbb{C}$-subscheme of dimension $\le w$. Thus $\mathrm{CH}_0((X \setminus Z')_\Omega)_{\mathbb{Q}} = 0$. Since $\mathbb{C}(X) \hookrightarrow \Omega$ and the kernel of base change on $\mathrm{CH}_0$ is torsion, $\mathrm{CH}_0((X \setminus Z')_{\mathbb{C}(X)})_{\mathbb{Q}} = 0$, and~\cite[Proposition~1]{BS83} implies that $X$ is balanced over $\mathbb{C}$ of weight $\le w$.
\end{proof}

\begin{theorem}[Master balancing theorem for finite quotients of abelian varieties]\label{thm:ab-master}
Let $A$ be a complex abelian variety of dimension $n \ge 2$, let $G \subset \mathrm{Aut}(A)$ be a finite group of automorphisms (as a variety), and let $X$ be any smooth projective birational model of $A/G$. Suppose $H^0(X, \Omega_X^q) = 0$ for all $q > w$ ($0 \le w < n$), and assume that for every integer $i$ with $\max\{3, w+1\} \le i \le n$, there exist a complex abelian variety $B_i$ of dimension $g_i$ and an algebraic cycle $\Gamma_i \in \mathrm{CH}^{g_i+1}(B_i \times A)_{\mathbb{Q}}$ such that
\begin{equation}\label{eq:ab-dom}
H^i(A, \mathbb{Q})^G \subset \mathrm{im}\bigl((\Gamma_i)_* : H^{i-2}(B_i, \mathbb{Q})(-1) \longrightarrow H^i(A, \mathbb{Q})\bigr).
\end{equation}
Then $X$ is balanced of weight $\le w$.
\end{theorem}

\begin{proof}
Let $p_G := \frac{1}{|G|} \sum_{g \in G} \Gamma_g \in \mathrm{CH}^n(A \times A)_{\mathbb{Q}}$ be the averaging projector, so that $p_G^{\circ 2} = p_G$ and ${}^t p_G = p_G$. Choose a $G$-invariant very ample divisor class $L_A$ on $A$ (by averaging any ample class over $G$ and taking a sufficiently high multiple). Let $h : Z_0 \hookrightarrow A$ be a smooth member of $|L_A|$, and let $\iota_2 : Z_2 \hookrightarrow A$ be a smooth complete intersection of $n - w$ general members of $|L_A|$, so $\dim Z_2 = w$ and $(\iota_2)_*(1) = L_A^{n-w}$; set $L_{Z_0} := h^* L_A$ and $L_{Z_2} := \iota_2^* L_A$.

By Lieberman's theorem~\cite[Theorem~2A11]{Kle68}, $B(A)$ holds, so Lemma~\ref{lem:pol-B}(1) provides pure inverse Lefschetz cycles $\Lambda_A^{(s, \mathrm{pure})} \in \mathrm{CH}^s(A \times A)_{\mathbb{Q}}$ ($0 \le s \le n - 1$). Because $L_A$ is $G$-invariant, $L_A$ and $(L_A^{n-s})^{-1}$ commute with $G^*$ in cohomology, hence $[p_G]$ commutes with $[\Lambda_A^{(s, \mathrm{pure})}]$ and with the cohomological K\"unneth projectors $\pi_j(A) \in H^{2n}(A \times A, \mathbb{Q})$. We construct cycles $\Pi_j^G \in \mathrm{CH}^n(A \times A)_{\mathbb{Q}}$ satisfying $p_G \circ \Pi_j^G = \Pi_j^G \circ p_G = \Pi_j^G$ and $[\Pi_j^G] = [p_G] \circ \pi_j(A) \circ [p_G]$ for all $0 \le j \le 2n$:

\begin{itemize}
    \item \emph{Range $j \ge 2n - w$ ($s := 2n - j \le w$):} Take $\Pi_j(A) := (\mathrm{id}_A \times \iota_2)_*\bigl((A \times L_{Z_2}^{w-s}) \cdot (\mathrm{id}_A \times \iota_2)^*\Lambda_A^{(s, \mathrm{pure})}\bigr)$ as in Theorem~\ref{thm:general-B}, and set $\Pi_j^G := p_G \circ \Pi_j(A) \circ p_G$. For any universal domain $\Omega \supset \mathbb{C}$ and $z' \in \mathrm{CH}_0(A_\Omega)_{\mathbb{Q}}$, $(\Pi_j^G)_*(z')$ is supported on $(Z_2^G)_\Omega$, where $Z_2^G := \bigcup_{g \in G} g(Z_2) \subset A$ has dimension $\le w$.
    \item \emph{Range $j < n$:} Take $\Pi_j(A) := (h \times \mathrm{id}_A)_*\bigl((L_{Z_0}^{n-1-j} \times A) \cdot (h \times \mathrm{id}_A)^*\Lambda_A^{(j, \mathrm{pure})}\bigr)$ and set $\Pi_j^G := p_G \circ \Pi_j(A) \circ p_G$. Since $\Pi_j^G = \frac{1}{|G|}\sum_{g \in G} (g^{-1} \circ h \times \mathrm{id}_A)_*(\dots)$, we have $(\Pi_j^G)_*(z') = 0$ for every $z' \in \mathrm{CH}_0(A_\Omega)_{\mathbb{Q}}$ (as $\dim Z_0 = n - 1$).
    \item \emph{Range $n \le j < 2n - w$ ($i := 2n - j$ satisfies $w < i \le n$):} By Lemma~\ref{lem:quot-transfer}(1), $H^0(A, \Omega_A^q)^G = 0$ for all $q > w$.
    \begin{itemize}
        \item If $i = 1$, then $H^1(A, \mathbb{Q})^G = H^{2n-1}(A, \mathbb{Q})^G = 0$, and we put $\Pi_{2n-1}^G := 0$.
        \item If $i = 2$, then $w \le 1$, so $H^{2,0}(A)^G = 0$ and $H^2(A, \mathbb{Q})^G \subset \mathrm{NS}(A)_{\mathbb{Q}}$. Since $L_A \in H^2(A, \mathbb{Q})^G$, the Hodge index pairing $(D, D') \mapsto \int_A L_A^{n-2} D D'$ is nondegenerate on $H^2(A, \mathbb{Q})^G$. Choosing a basis of smooth divisors $D_1, \dots, D_\rho$ for $H^2(A, \mathbb{Q})^G$ with Gram matrix $M_{ab} = \int_A L_A^{n-2} D_a D_b$ and curves $C_b := L_A^{n-2} \cdot D_b$, the cycle $\Pi_{2n-2}^G := p_G \circ \bigl(\sum_{a,b} (M^{-1})_{ab} D_a \times C_b\bigr) \circ p_G$ has class $[p_G] \circ \pi_{2n-2}(A) \circ [p_G]$ and annihilates $\mathrm{CH}_0(A_\Omega)_{\mathbb{Q}}$.
        \item If $i \ge 3$ and $H^j(A, \mathbb{Q})^G = 0$, put $\Pi_j^G := 0$. Otherwise, let $B_i$ and $\Gamma_i \in \mathrm{CH}^{g_i+1}(B_i \times A)_{\mathbb{Q}}$ satisfy~\eqref{eq:ab-dom}. Replacing $B_i$ by $B_i \times E^c$ (for an elliptic curve $E$) and pushing $\Gamma_i$ forward along $B_i \times \{0\} \hookrightarrow B_i \times E^c$ if necessary, we may assume $g_i \ge k := i - 2$. Since $B_i$ is an abelian variety, $B(B_i)$ holds by Lieberman's theorem~\cite[Theorem~2A11]{Kle68}, so Lemma~\ref{lem:pol-B}(2) provides $\widetilde{\Lambda}_{B_i}^{(k)} \in \mathrm{CH}^k(B_i \times B_i)_{\mathbb{Q}}$ polarizing $H^{2g_i-k}(B_i, \mathbb{Q})$ and vanishing in all other degrees. Define
        \[
        \widetilde{T}_{j,\mathrm{cyc}} := p_G \circ \Delta_{L_A^{n-i}} \circ \Gamma_i \circ \widetilde{\Lambda}_{B_i}^{(k)} \circ {}^t\Gamma_i \circ p_G \in \mathrm{CH}^n(A \times A)_{\mathbb{Q}}.
        \]
        Since $(p_G)_* \circ (\Gamma_i)_* : H^k(B_i, \mathbb{Q}) \twoheadrightarrow H^i(A, \mathbb{Q})^G$ is surjective and ${}^t p_G = p_G$, Poincar\'e duality implies that $({}^t\Gamma_i)_* : H^j(A, \mathbb{Q})^G \hookrightarrow H^{2g_i-k}(B_i, \mathbb{Q})$ is injective. For $u, v \in H^j(A, \mathbb{Q})^G$,
        \[
        (-1)^{\frac{k(k-1)}{2}} \int_A \bigl((p_G)_* (\Gamma_i)_* (\widetilde{\Lambda}_{B_i}^{(k)})_* ({}^t\Gamma_i)_*(u)\bigr) \cup v = Q_{B_i}^{(k)}\bigl(({}^t\Gamma_i)_*(u), ({}^t\Gamma_i)_*(v)\bigr),
        \]
        which is nondegenerate on $H^j(A, \mathbb{Q})^G$. Since $L_A^{n-i} : H^i(A, \mathbb{Q})^G \xrightarrow{\sim} H^j(A, \mathbb{Q})^G$ is an isomorphism commuting with $(p_G)_*$, $\widetilde{T}_{j,\mathrm{cyc}}$ acts as an automorphism on $H^j(A, \mathbb{Q})^G$ and as $0$ on all other K\"unneth degrees and on $(1 - (p_G)_*)H^j(A, \mathbb{Q})$. By Cayley--Hamilton, $\Pi_j^G := P_j(\widetilde{T}_{j,\mathrm{cyc}}) \circ \widetilde{T}_{j,\mathrm{cyc}}$ has class $[p_G] \circ \pi_j(A) \circ [p_G]$ and satisfies $p_G \circ \Pi_j^G = \Pi_j^G \circ p_G = \Pi_j^G$. Moreover, since $\dim \Gamma_i = (g_i + n) - (g_i + 1) = n - 1$, choosing a cycle representative of $\Gamma_i$ and resolving each irreducible component $W_\alpha \subset B_i \times A$ of its support to a smooth projective $(n-1)$-fold $\widetilde{W}_\alpha$ shows (as in Remark~\ref{rem:corr-witness}) that $({}^t\Gamma_i)_* \circ (p_G)_*$---and hence $(\Pi_j^G)_*$---vanishes on $\mathrm{CH}_0(A_\Omega)_{\mathbb{Q}}$.
    \end{itemize}
\end{itemize}

Set $\widetilde{\Gamma}_2^G := \sum_{j \ge 2n-w} \Pi_j^G$ and $\widetilde{\Gamma}_1^G := \sum_{j < 2n-w} \Pi_j^G$, and put $\widetilde{B}_G := \widetilde{\Gamma}_1^G + \widetilde{\Gamma}_2^G$. Then $p_G \circ \widetilde{B}_G = \widetilde{B}_G \circ p_G = \widetilde{B}_G$, and $E' := p_G - \widetilde{B}_G \in \mathrm{CH}^n(A \times A)_{\mathbb{Q}}$ is homologically trivial. Since $h(A)_{\mathbb{Q}}$ is Kimura finite-dimensional~\cite[Example~9.1]{Kim05}, \cite[Proposition~7.5]{Kim05} gives $(E')^{\circ N_0} = 0$ for some $N_0 \ge 1$. Using $p_G^{\circ r} = p_G$ and $p_G \circ \widetilde{B}_G = \widetilde{B}_G \circ p_G = \widetilde{B}_G$ (so $p_G$ and $\widetilde{B}_G$ commute), expanding $(p_G - \widetilde{B}_G)^{\circ N_0} = 0$ yields
\[
p_G = \widetilde{B}_G \circ R(\widetilde{B}_G) = \widetilde{\Gamma}_1^G \circ R(\widetilde{B}_G) + \widetilde{\Gamma}_2^G \circ R(\widetilde{B}_G) \quad \text{in } \mathrm{CH}^n(A \times A)_{\mathbb{Q}},
\]
where $R(t) := \sum_{r=1}^{N_0} \binom{N_0}{r} (-1)^{r-1} t^{r-1}$. For any universal domain $\Omega \supset \mathbb{C}$ containing $\mathbb{C}(X)$ and any $z \in \mathrm{CH}_0(A_\Omega)_{\mathbb{Q}}^G$, putting $z' := R(\widetilde{B}_G)_*(z)$ gives $z = (p_G)_*(z) = (\widetilde{\Gamma}_1^G)_*(z') + (\widetilde{\Gamma}_2^G)_*(z') = (\widetilde{\Gamma}_2^G)_*(z')$, which is supported on $(Z_2^G)_\Omega$ with $\dim Z_2^G \le w$. Lemma~\ref{lem:quot-transfer}(2) therefore proves that $X$ is balanced over $\mathbb{C}$ of weight $\le w$.
\end{proof}

Combining Theorem~\ref{thm:ab-master} with Abdulali's realization of CM Hodge structures~\cite{Abd05} and the recent proof of the rational Hodge Conjecture for CM abelian varieties~\cite{OAI26CM, vHS26} immediately settles the \BalConj\ in every dimension and weight for all finite quotients of CM abelian varieties.

\begin{theorem}[Finite quotients of CM abelian varieties in every dimension]\label{thm:CM-quot}
Let $A$ be a complex abelian variety of CM type of dimension $n \ge 1$, let $G \subset \mathrm{Aut}(A)$ be a finite group of automorphisms (as a variety), and let $X$ be any smooth projective birational model of $A/G$. Using the rational Hodge Conjecture for complex CM abelian varieties~\cite{OAI26CM, vHS26}, the \BalConj\ holds for $X$ and for every $0 \le w < n$.
\end{theorem}

\begin{proof}
The case $n = 1$ is immediate (by~\cite[Proposition~2.4]{BV96}, $w = 0$ requires $H^{1,0}(X) = 0$, i.e., $X \cong \mathbb{P}^1$), so assume $n \ge 2$. If $H^0(X, \Omega_X^q) \ne 0$ for some $q > w$, then $X$ is not balanced of weight $\le w$ by~\cite[Proposition~2.4]{BV96}. Assume now that $H^0(X, \Omega_X^q) = 0$ for all $q > w$. By Lemma~\ref{lem:quot-transfer}(1), $H^0(A, \Omega_A^q)^G = 0$ for all $q > w$, so for every $i$ with $\max\{3, w+1\} \le i \le n$, the rational sub-Hodge structure $V_i := H^i(A, \mathbb{Q})^G$ lies in $F_h^1 H^i(A, \mathbb{Q})$.

If $V_i = 0$, we may take $\Gamma_i = 0$. Otherwise, $V_i(1)$ is an effective polarizable rational Hodge structure of weight $i - 2$ whose Hodge group is a quotient of the torus $\mathrm{Hg}(A)$, i.e., $V_i(1)$ is of CM type. Decomposing $V_i(1)$ into irreducible CM summands and applying Abdulali~\cite[Theorems~3 and~4]{Abd05} to each nontrivial summand (and taking a power of a CM elliptic curve for any Tate summand $\mathbb{Q}(-(i-2)/2)$ when $i$ is even), we obtain a complex CM abelian variety $B_i$ of dimension $g_i$ such that $V_i(1)$ occurs as a direct summand of $H^{i-2}(B_i, \mathbb{Q})$. By Poincar\'e duality on $B_i$, the resulting morphism of Hodge structures $H^{i-2}(B_i, \mathbb{Q})(-1) \twoheadrightarrow V_i \hookrightarrow H^i(A, \mathbb{Q})$ corresponds to a rational Hodge class of type $(g_i + 1, g_i + 1)$ in
\[
H^{2g_i - i + 2}(B_i, \mathbb{Q}) \otimes H^i(A, \mathbb{Q}) \subset H^{2g_i + 2}(B_i \times A, \mathbb{Q}).
\]
Since $B_i \times A$ is a complex CM abelian variety, the rational Hodge Conjecture for CM abelian varieties~\cite{OAI26CM, vHS26} represents this Hodge class by an algebraic cycle $\Gamma_i \in \mathrm{CH}^{g_i+1}(B_i \times A)_{\mathbb{Q}}$ satisfying~\eqref{eq:ab-dom}. Theorem~\ref{thm:ab-master} therefore proves that $X$ is balanced of weight $\le w$.
\end{proof}

Finally, the exact same master theorem yields a higher-dimensional companion (independent of~\cite{OAI26CM, vHS26}) for stably nondegenerate abelian varieties of Albert type~I or~II (in particular, all powers of very general polarized abelian varieties):

\begin{corollary}[Finite quotients of stably nondegenerate abelian varieties of type~I or~II]\label{cor:stably-nondeg}
Let $A$ be a stably nondegenerate complex abelian variety of dimension $n \ge 2$ all of whose simple components are of Albert type~I or~II (for example, any finite power of a very general polarized abelian variety, or any product of simple abelian varieties of Albert type~I or~II whose Hodge group equals its Lefschetz group), let $G \subset \mathrm{Aut}(A)$ be a finite group of automorphisms (as a variety), and let $X$ be any smooth projective birational model of $A/G$. Then the \BalConj\ holds for $X$ and for every $0 \le w < n$.
\end{corollary}

\begin{proof}
If $H^0(X, \Omega_X^q) \ne 0$ for some $q > w$, then $X$ is not balanced of weight $\le w$ by~\cite[Proposition~2.4]{BV96}; assume therefore that $H^0(X, \Omega_X^q) = 0$ for all $q > w$. By Lemma~\ref{lem:quot-transfer}(1) and Hodge symmetry, $H^i(A, \mathbb{Q})^G \subset F_h^1 H^i(A, \mathbb{Q})$ for all $i > w$.

By Hazama~\cite[\S5, proof of Theorem~5.1]{Haz94}, for a stably nondegenerate abelian variety $A$ all of whose simple components are of Albert type~I or~II, we have $F_h^1 H^i(A, \mathbb{Q}) = \mathrm{NS}(A)_{\mathbb{Q}} \cdot H^{i-2}(A, \mathbb{Q})$ for all $i \ge 2$. Choosing a basis of smooth divisors $D_1, \dots, D_\rho$ for $\mathrm{NS}(A)_{\mathbb{Q}}$, let $B := A^\rho$ (dimension $d_B = \rho n$) with projections $\mathrm{pr}_b : A^\rho \to A$ and coordinate embeddings $\iota_a : A \hookrightarrow A^\rho$ (putting $0$ in the remaining $\rho - 1$ factors), and set $\Gamma := \sum_{a=1}^\rho (\iota_a \times \mathrm{id}_A)_*(\Delta_{D_a}) \in \mathrm{CH}^{d_B+1}(B \times A)_{\mathbb{Q}}$. For every $i \ge 3$, $1 \le b \le \rho$, and $\beta \in H^{i-2}(A, \mathbb{Q})$, since $\mathrm{pr}_b \circ \iota_a$ is constant for $a \ne b$ and $\deg(\beta) = i - 2 \ge 1$, the cross terms $a \ne b$ vanish and we obtain $\Gamma_*(\mathrm{pr}_b^*\beta) = D_b \cup \beta$. Hence $\mathrm{im}(\Gamma_*) = \mathrm{NS}(A)_{\mathbb{Q}} \cdot H^{i-2}(A, \mathbb{Q}) = F_h^1 H^i(A, \mathbb{Q}) \supset H^i(A, \mathbb{Q})^G$, and Theorem~\ref{thm:ab-master} concludes the proof.
\end{proof}

\begin{remark}[Non-abelian ambient varieties]\label{rem:non-ab}
The proof of Theorem~\ref{thm:ab-master} uses only three properties of the smooth connected projective ambient variety $Y$ of dimension $n \ge 2$: Kimura finite-dimensionality of $h(Y)_{\mathbb{Q}}$, the Lefschetz Standard Conjecture $B(Y)$, and the correspondence domination~\eqref{eq:ab-dom} by smooth projective varieties $B_i$ of pure dimension $g_i \ge i - 2$ satisfying $B(B_i)$ in degrees $\le i - 2$. Consequently, the same argument applies verbatim to any smooth projective birational model $X$ of a finite quotient $Y/G$ whenever $Y$ enjoys those three properties. In particular, products of curves, abelian varieties, and smooth projective surfaces with $p_g = 0$ already satisfy the first two properties, so~\eqref{eq:ab-dom} alone suffices for their finite quotients.
\end{remark}

\section{Anti-Symplectic Quotients of Borcea--Voisin Calabi--Yau Threefolds}

In~\cite[Remark~3.6 and Table~1]{BV26}, the resolution $X = \widetilde{Y/\tau}$ of the quotient of a strict Calabi--Yau threefold $Y$ by an anti-symplectic involution $\tau$ with isolated fixed points ($\kappa(X) = 0$, $H^{q,0}(X) = 0$ for all $q > 0$, $b_3(X) > 0$) was identified as a primary test case for the \BalConj\ in dimension three. Using Lemma~\ref{lem:quot-transfer}(2), we show that an infinite family of such quotients---arising from Borcea--Voisin Calabi--Yau threefolds~\cite{Voi93, Bor97}---satisfies the \BalConj, requiring neither Kimura finite-dimensionality nor the surface Bloch theorem (as implemented in~\cite{BV26}).

\begin{theorem}[Anti-symplectic Borcea--Voisin quotients]\label{thm:BV-quot}
Let $S$ be a smooth projective complex K3 surface carrying two distinct commuting anti-symplectic involutions $\iota_S, \tau_S \in \mathrm{Aut}(S)$ with $\mathrm{Fix}(\iota_S) = \bigsqcup_{j=1}^r C_j \ne \emptyset$. Let $E$ be a complex elliptic curve with $\iota_E(z) = -z$ and a nonzero $2$-torsion translation $t_a(z) = z + a$ ($a \in E[2] \setminus \{0\}$), and let $Y = \widetilde{(S \times E)/(\iota_S, \iota_E)}$ be the smooth Borcea--Voisin Calabi--Yau threefold obtained by blowing up the $4r$ disjoint singular curves (isomorphic to $C_j \times E[2]$) in $(S \times E)/(\iota_S, \iota_E)$. Then:
\begin{enumerate}
    \item The involution $(\tau_S, t_a)$ of $S \times E$ descends to an anti-symplectic involution $\tau \in \mathrm{Aut}(Y)$ having exactly $16$ isolated fixed points, each with local tangent action $-\mathrm{id}$.
    \item Blowing up the $16$ isolated terminal $\frac{1}{2}(1,1,1)$ singularities of $Y/\tau$ yields a smooth projective threefold $X = \widetilde{Y/\tau}$ with terminal minimal model $Y/\tau$ ($2K_{Y/\tau} \sim 0$, $K_{Y/\tau} \not\sim 0$), Kodaira dimension $\kappa(X) = 0$, $H^{q,0}(X) = 0$ for all $q > 0$, and $b_3(X) \ge 4\sum_{j=1}^r g(C_j)$.
    \item $X$ is balanced of weight~$0$, confirming the \BalConj\ for $X$ in every weight $w \in \{0, 1, 2\}$.
\end{enumerate}
\end{theorem}

\begin{proof}
(1) Put $\sigma_S := \tau_S \iota_S$. Because $\iota_S$ and $\tau_S$ are distinct commuting anti-symplectic involutions on $S$, their product $\sigma_S$ is a nontrivial symplectic involution; by Nikulin's theorem~\cite[\S5]{Nik79}, $\mathrm{Fix}(\sigma_S)$ consists of exactly $8$ isolated points, at each of which $d\sigma_S = -\mathrm{id}$. Since $2a = 0$, $(\tau_S, t_a)$ commutes with $(\iota_S, \iota_E)$ and maps each fixed curve $C_j \times \{e_0\}$ ($e_0 \in E[2]$) onto the disjoint curve $\tau_S(C_j) \times \{e_0 + a\}$ (as $a \ne 0$). Hence $(\tau_S, t_a)$ lifts to an anti-symplectic involution $\tau$ on the blowup $Y$ acting freely on the exceptional locus $E_Y$ (permuting the $4r$ components of $E_Y$ in $2r$ free pairs).

Away from $E_Y$, $Y \setminus E_Y = \bigl((S \times E) \setminus (\mathrm{Fix}(\iota_S) \times E[2])\bigr)/\langle(\iota_S, \iota_E)\rangle$. A point $\overline{(s, e)} \in Y \setminus E_Y$ is fixed by $\tau$ if and only if either $(\tau_S(s), e + a) = (s, e)$ (impossible since $a \ne 0$) or $(\tau_S(s), e + a) = (\iota_S(s), -e)$, i.e., $\sigma_S(s) = s$ and $2e = a$. Since $a \ne 0$, every solution $e \in E$ to $2e = a$ satisfies $e \notin E[2]$; thus all $8 \times 4 = 32$ such pairs $(s, e)$ lie automatically outside $\mathrm{Fix}(\iota_S) \times E[2]$ (even when $s \in \mathrm{Fix}(\iota_S)$), and $(\iota_S, \iota_E)$ acts freely on them (as $-e \ne e$), pairing them into exactly $16$ isolated fixed points of $\tau$ on $Y$. At each fixed point $\overline{(s, e)}$, the lift of $\tau$ fixing $(s, e)$ is $(\iota_S, \iota_E) \circ (\tau_S, t_a) = (\sigma_S, z \mapsto -z + a)$, whose differential is $(d\sigma_S|_s, -1) = -\mathrm{id}$.

(2) Since $Y$ is a strict Calabi--Yau threefold ($K_Y \cong \mathcal{O}_Y$, $H^{1,0}(Y) = H^{2,0}(Y) = 0$, $H^{3,0}(Y) = \mathbb{C}\cdot \Omega_Y$) and $\tau^*\Omega_Y = -\Omega_Y$, the quotient $\bar{Y} := Y/\tau$ has $16$ isolated $\frac{1}{2}(1,1,1)$ terminal singularities, $K_{\bar{Y}} \not\sim 0$, and $2K_{\bar{Y}} \sim 0$. Blowing up these $16$ points yields $p : X \to \bar{Y}$ with $K_X = p^* K_{\bar{Y}} + \frac{1}{2}\sum_{k=1}^{16} E_k$ ($E_k \cong \mathbb{P}^2$), giving $\kappa(X) = 0$. By Lemma~\ref{lem:quot-transfer}(1) applied to $(Y, \langle\tau\rangle)$, $H^{q,0}(X) \cong H^{q,0}(Y)^\tau = 0$ for all $q > 0$.

For $b_3(X)$, write $E_{\mathrm{pt}} := \bigsqcup_{k=1}^{16} E_k \subset X$. Since $\bar{Y}$ has only quotient singularities, $H^3(\bar{Y}, \mathbb{Q}) \cong H^3(Y, \mathbb{Q})^\tau$ is a pure Hodge structure of weight~$3$. In the Mayer--Vietoris exact sequence of mixed Hodge structures~\cite{Del74}
\[
H^2(E_{\mathrm{pt}}, \mathbb{Q}) \longrightarrow H^3(\bar{Y}, \mathbb{Q}) \xrightarrow{\;p^*\;} H^3(X, \mathbb{Q}) \longrightarrow H^3(E_{\mathrm{pt}}, \mathbb{Q}) = 0,
\]
the leftmost map vanishes by strictness of weights ($H^2(E_{\mathrm{pt}}, \mathbb{Q})$ has pure weight~$2$), so $H^3(X, \mathbb{Q}) \cong H^3(Y, \mathbb{Q})^\tau$. On $Y$, the exceptional $\mathbb{P}^1$-bundles over $\mathrm{Fix}(\iota_S) \times E[2]$ contribute the direct summand $\bigoplus_{e \in E[2]} H^1(\mathrm{Fix}(\iota_S), \mathbb{Q})(-1) \subset H^3(Y, \mathbb{Q})$. Because $\tau$ swaps $e \leftrightarrow e + a$ in two disjoint free pairs, on each pair $\{e, e+a\}$ the pullback $\tau^*$ acts as $(u, v) \mapsto (\tau_S^* v, \tau_S^* u)$ with invariant subspace $\{(u, \tau_S^* u)\} \cong H^1(\mathrm{Fix}(\iota_S), \mathbb{Q})(-1)$; hence the $\tau$-invariant part of this summand is isomorphic to $H^1(\mathrm{Fix}(\iota_S), \mathbb{Q})(-1)^{\oplus 2}$, giving $b_3(X) \ge 4\sum_{j=1}^r g(C_j)$.

(3) Let $G := \langle (\iota_S, \iota_E), (\tau_S, t_a) \rangle \cong (\mathbb{Z}/2\mathbb{Z})^2 \subset \mathrm{Aut}(S \times E)$, so that $X$ is a smooth projective birational model of $(S \times E)/G$. Fix a universal domain $\Omega \supset \mathbb{C}$ containing $\mathbb{C}(X)$. Since $\tau_S$ is an anti-symplectic involution on the K3 surface $S$, the quotient $q_{\tau_S} : S \to S/\tau_S$ is a flat finite morphism of degree~$2$ onto a smooth rational or Enriques surface. By Bloch--Kas--Lieberman~\cite{BKL76}, $\mathrm{CH}_0((S/\tau_S)_\Omega)^0 = 0$. Fixing a $\mathbb{C}$-point $s_0 \in S(\mathbb{C})$ and setting $c_0 := \frac{1}{2}([s_0] + [\tau_S(s_0)]) \in \mathrm{CH}_0(S)_{\mathbb{Q}}$, flat pullback along $q_{\tau_S}$ gives
\[
[y] + [\tau_S(y)] = q_{\tau_S}^*[q_{\tau_S}(y)] = q_{\tau_S}^*[q_{\tau_S}(s_0)] = 2c_0 \quad \text{in } \mathrm{CH}_0(S_\Omega)_{\mathbb{Q}}
\]
for every $y \in S(\Omega)$. On $E_\Omega$, the isomorphism $\mathrm{CH}_0(E_\Omega)^0 \xrightarrow{\sim} E(\Omega)$ and $2a = 0$ give $2([e+a] - [e]) = 2([a] - [0]) = 0$ in $\mathrm{CH}_0(E_\Omega)$, hence $[e+a] = [e]$ in $\mathrm{CH}_0(E_\Omega)_{\mathbb{Q}}$, while $[e] + [-e] = 2[0]$ in $\mathrm{CH}_0(E_\Omega)$ for every $e \in E(\Omega)$. Therefore, for every $(x, e) \in S(\Omega) \times E(\Omega)$, using $\sigma_S = \tau_S \iota_S$, the $G$-orbit sum in $\mathrm{CH}_0((S \times E)_\Omega)_{\mathbb{Q}}$ reduces to
\begin{align*}
[(x, e)] + [(\tau_S(x), e+a)] &+ [(\iota_S(x), -e)] + [(\sigma_S(x), -e+a)] \\
&= \bigl([x] + [\tau_S(x)]\bigr) \times [e] + \bigl([\iota_S(x)] + [\tau_S(\iota_S(x))]\bigr) \times [-e] \\
&= 2c_0 \times \bigl([e] + [-e]\bigr) = 4(c_0 \times [0]).
\end{align*}
Since every class $z \in \mathrm{CH}_0((S \times E)_\Omega)_{\mathbb{Q}}^G$ satisfies $z = \frac{1}{4}\sum_{g \in G} g_*(z)$ and is therefore a $\mathbb{Q}$-linear combination of $G$-orbit sums, $\mathrm{CH}_0((S \times E)_\Omega)_{\mathbb{Q}}^G$ is supported on the $0$-dimensional $\mathbb{C}$-subscheme $Z := \{s_0, \tau_S(s_0)\} \times \{0\} \subset S \times E$. Applying Lemma~\ref{lem:quot-transfer}(2) with $w = 0$ proves that $X$ is balanced over $\mathbb{C}$ of weight~$0$, confirming the \BalConj\ for $X$ in every weight $w \in \{0, 1, 2\}$.
\end{proof}

\begin{example}[Explicit family with $b_3(X) \ge 40$]\label{ex:sextic-BV}
Let $S \subset \mathbb{P}(3, 1, 1, 1)$ be the smooth K3 double plane $u^2 = F(x_0, x_1, x_2)$ branched over a general smooth plane sextic $F(x_0, x_1, x_2) = 0$ invariant under $(x_0, x_1, x_2) \mapsto (-x_0, -x_1, x_2)$. Take the covering involution $\iota_S(u, x_0, x_1, x_2) = (-u, x_0, x_1, x_2)$ (fixing the smooth genus-$10$ curve $C = \{u = 0\}$) and $\tau_S(u, x_0, x_1, x_2) = (-u, -x_0, -x_1, x_2) = (u, x_0, x_1, -x_2)$ (anti-symplectic, fixing the double cover of $\{x_2 = 0\}$, a smooth genus-$2$ curve). Their product $\sigma_S(u, x_0, x_1, x_2) = (u, -x_0, -x_1, x_2)$ is a Nikulin symplectic involution fixing $2$ points above $[0:0:1]$ and the $6$ points of $C \cap \{x_2 = 0\}$. By Theorem~\ref{thm:BV-quot}, the resulting terminal $\kappa = 0$ threefold $X = \widetilde{Y/\tau}$ satisfies $H^{q,0}(X) = 0$ for all $q > 0$, $b_3(X) \ge 40$, and is balanced of weight~$0$.
\end{example}

\begin{remark}[Kimura finite-dimensionality and Chow--K\"unneth decomposition]\label{rem:BV-kimura}
Because $X = \widetilde{Y/\tau}$ in Theorem~\ref{thm:BV-quot} is a smooth projective complex threefold balanced of weight~$0$ (i.e., $A_0(X) = 0$, which also forces representability of $\mathrm{CH}_1(X)_{\mathrm{alg}}$ via~\cite{BS83}), the theorems of Gorchinskiy--Guletskii~\cite[\S5]{GG12} and Vial~\cite[Theorem~4]{Via13} imply that its rational Chow motive $h(X)_{\mathbb{Q}}$ is of abelian type---hence Kimura finite-dimensional and satisfying Voevodsky's Nilpotence Conjecture---and admits a Chow--K\"unneth decomposition
\[
h(X)_{\mathbb{Q}} \;\cong\; \mathbf{1} \oplus \mathbb{L}^{\oplus b_2(X)} \oplus \bigl(h^1(J) \otimes \mathbb{L}\bigr) \oplus (\mathbb{L}^2)^{\oplus b_2(X)} \oplus \mathbb{L}^3,
\]
where $J$ is an abelian variety isogenous to the intermediate Jacobian $J^2(X)$. This holds even for general K3 surfaces $S$ in Example~\ref{ex:sextic-BV}, for which Kimura finite-dimensionality of $h(S)_{\mathbb{Q}}$ and $h(Y)_{\mathbb{Q}}$ remains open.
\end{remark}

\begin{remark}[Sharpening the $\kappa = 0$ open frontier]\label{rem:sharp-frontier}
Together, Theorem~\ref{thm:ab3} and Theorem~\ref{thm:BV-quot} show that neither being a finite quotient of an abelian threefold nor being an anti-symplectic terminal quotient of a strict Calabi--Yau threefold with $b_3 > 0$ suffices by itself to place a $\kappa = 0$ threefold outside the reach of the \BalConj. A genuinely open benchmark for weight-$0$ balancing in Kodaira dimension~$0$ is obtained by enforcing Picard rank~$1$ on the cover: let $Y = Q_1 \cap Q_2 \cap Q_3 \cap Q_4 \subset \mathbb{P}^7$ be the intersection of four general quadrics invariant under $\tau = \mathrm{diag}(+1^5, -1^3)$ on $\mathbb{P}^7$. By Bertini and Lefschetz, $Y$ is a smooth strict Calabi--Yau threefold with $\rho(Y) = 1$, $\chi_{\mathrm{top}}(Y) = -128$, and $b_3(Y) = 132$. On $\mathrm{Fix}(\tau) = \mathbb{P}^4_+ \sqcup \mathbb{P}^2_-$, four general quadrics miss $\mathbb{P}^2_-$ and cut $\mathbb{P}^4_+$ transversely in $16$ isolated points where $T_p Y = N_{\mathbb{P}^4_+/\mathbb{P}^7, p}$ carries $d\tau_p = -\mathrm{id}$. The Lefschetz fixed-point formula $4 - \mathrm{Tr}(\tau^* | H^3(Y)) = 16$ gives $b_3(X) = \dim H^3(Y, \mathbb{Q})^\tau = 60$ for the resolution $X = \widetilde{Y/\tau}$ ($\kappa(X) = 0$, $H^{q,0}(X) = 0$ for $q > 0$). Here the terminal minimal model $Y/\tau$ has $\rho(Y/\tau) = 1$ (hence admits no fibration), and although projection from $\mathbb{P}^4_+$ resolves to a genus-$5$ curve fibration $X \to \mathbb{P}^2$, $X$ admits no morphism onto a curve and no good pencil or good fibration (pullbacks of lines from $\mathbb{P}^2$ have $p_g = 5 > 0$), so $X$ lies beyond Theorems~\ref{thm:ab3} and~\ref{thm:BV-quot} as well as~\cite{BV26}. (Note that on the special codimension-$\ge 6$ subfamily where the four quadrics are simultaneously diagonal in the three $\tau$-anti-invariant coordinates, W.~Hu~\cite{Hu12} proved $A_0(X) = 0$ by decomposing $\tau$ as a product of three coordinate involutions with Fano quotients; for four general $\tau$-invariant quadrics in $\mathbb{P}^7$, no such extra involutions exist and weight-$0$ balancing remains open.)
\end{remark}

\end{document}